\documentclass[11pt,a4paper]{article}

\usepackage[T1]{fontenc}
\usepackage{lmodern}
\usepackage[textwidth=150mm,textheight=230mm,centering]{geometry}
\usepackage{amsmath,amssymb,mathtools,amsthm}
\usepackage{graphicx,tikz,booktabs,multirow,placeins}
\usepackage[font=small,labelfont=bf,labelsep=period]{caption}
\usepackage{microtype,cite,xurl}
\usepackage[hidelinks,unicode]{hyperref}

\hypersetup{
  pdftitle={Directional Derivative Superconvergence of Symmetric Interior Penalty Galerkin Method},
  pdfauthor={Zhuhan Jiang and Zhimin Zhang},
  pdfkeywords={Symmetric interior penalty Galerkin, natural superconvergence,
               Poisson equation, periodic triangular meshes}
}
\allowdisplaybreaks[3]
\numberwithin{equation}{section}
\theoremstyle{plain}
\newtheorem{theorem}{Theorem}[section]
\newtheorem{lemma}[theorem]{Lemma}
\theoremstyle{remark}
\newtheorem{remark}[theorem]{Remark}

\newcommand{\norm}[1]{\left\lVert#1\right\rVert}
\newcommand{\abs}[1]{\left\lvert#1\right\rvert}
\newcommand{\one}{\boldsymbol{1}}
\newcommand{\grad}{\nabla}

\title{\bfseries Directional Derivative Superconvergence of\\
       Symmetric Interior Penalty Galerkin Method}
\author{Zhuhan Jiang\thanks{Corresponding author. Email: \href{mailto:ib0635@wayne.edu}{ib0635@wayne.edu}.}
  \qquad
  Zhimin Zhang\thanks{Email: \href{mailto:ag7761@wayne.edu}{ag7761@wayne.edu}.}\\[0.4em]
  {\normalsize\itshape Department of Mathematics, Wayne State University, Detroit, MI 48202, USA}}
\date{}

\begin{document}
\maketitle
\vspace{-1.5em}

\begin{abstract}
In this work, we investigate natural superconvergence points of directional derivatives for the symmetric interior penalty Galerkin (SIPG) method. We consider the Poisson equation as a model problem and employ linear and quadratic SIPG approximations on regularly patterned triangular meshes.
	For piecewise linear elements, we identify three point-direction pairs per triangle at which the directional derivative achieves second-order accuracy for every fixed penalty parameter $\sigma>3$. For piecewise quadratic elements, we establish third-order accuracy of the directional derivative at special point-direction pairs associated with two coercive penalty parameter values. In addition, we construct a counterexample demonstrating that universal superconvergence points for the gradient do not exist for the linear approximation. Numerical experiments confirm the predicted convergence rates.


\end{abstract}

\section{Introduction}

When higher-order accuracy occurs at certain points in the original finite element approximation, without any postprocessing or recovery procedure, the phenomenon is referred to as natural superconvergence.
For conforming elements on locally translation-invariant meshes, Babu\v{s}ka et al.~\cite{BabuskaEtAl1996} identified derivative
superconvergence points by using computer algorithms to locate common zeros of certain polynomials on a
reference cell, without explicitly constructing the polynomials. Shortly thereafter, Zhang used an orthogonal decomposition to construct these
polynomials explicitly on rectangular meshes for the Poisson equation~\cite{Zhang1998}
and for harmonic functions~\cite{Zhang2002}. Lin and Zhang extended this
approach to four mesh patterns consisting of right triangles~\cite{LinZhang2004}
and to equilateral triangles~\cite{LinZhang2005Equilateral}.
The same approach has also been applied to hexahedral, prismatic, and
tetrahedral elements~\cite{ZhangLin2005ThreeD,LinZhang2008}.

However, many practical problems, such as groundwater flow in
heterogeneous porous media~\cite{Craig2015}, heat conduction in composite
materials~\cite{AlSanea1995}, and convection-diffusion problems with sharp
solution gradients~\cite{Roos2008}, involve spatially varying coefficients,
material interfaces, or localized layers, for which discontinuous Galerkin
(DG) methods provide a flexible discretization framework.
Various DG methods have been developed, including
interior penalty methods
\cite{Arnold1982,ABCM2002,SunWheeler2005,MullerSchotzauSchwab2017},
local discontinuous Galerkin (LDG) methods
\cite{CockburnShu1998,CastilloEtAl2000,CockburnEtAl2001},
and hybridizable DG (HDG) methods
\cite{CockburnDongGuzman2008,CockburnGopalakrishnanLazarov2009,CockburnEtAl2009}.

Considerable research has been devoted to the
superconvergence properties of DG methods.
Adjerid and Baccouch~\cite{AdjeridBaccouch2012} identified Radau
superconvergence points for a two-dimensional elliptic LDG approximation
on Cartesian meshes. Cao et al.~\cite{CaoEtAl2015} proved pointwise
superconvergence of LDG approximations and their derivatives
for two-dimensional linear hyperbolic equations.
 For one-dimensional elliptic problems, Chen~\cite{Chen2006} established $O(h^{k+1})$ superconvergence of SIPG derivatives at Gauss points using an over-penalization scaling of \(O(h^{-3})\), as well as $O(h^{k+1/2})$ convergence for odd polynomial degrees on uniform meshes. Both results are established in a weighted discrete norm rather than in terms of uniform pointwise error estimates.
On triangular meshes,
Song and Zhang~\cite{SongZhang2015} established superconvergence of the gradient through polynomial-preserving recovery applied to
an over-penalized SIPG solution. This result relies on a postprocessing technique rather than on natural superconvergence. Guo et al.~\cite{GuoZhongQiu2013} utilized Fourier approach to derive superconvergence
	at Radau points for DG and LDG approximations to linear hyperbolic
	and parabolic equations, respectively. They considered $P_k$ elements
	in one dimension and restricted their two-dimensional DG analysis
	to tensor-product $Q_k$ elements.
The analysis relied on the explicit eigenvalues of the amplification matrix and is confined to the special case of a single Fourier mode solution.

In this paper, we investigate the natural superconvergence of directional derivatives of the SIPG approximation
to the Poisson equation on regularly patterned triangular meshes. Our main contributions can be summarized in the following three points.

Firstly, we develop a systematic approach to identifying natural superconvergence points for directional derivatives of SIPG approximations.
Starting from the nodal interpolation errors of quadratic and cubic monomials for linear and quadratic elements, respectively, we construct the local leading-order error profiles through periodic SIPG correction problems.
These error profiles incorporate the effects of the SIPG numerical fluxes and penalty parameter, enabling us to identify the point--direction pairs at which
the leading-order errors in the directional derivatives vanish. For $P_1$ elements, we characterize three
point--direction pairs per triangle for every fixed penalty parameter
$\sigma>3$. For $P_2$ elements, we identify one point--direction pair
per triangle at $\sigma_1\approx7.32029$ and two point--direction pairs per triangle
at $\sigma_2\approx10.25224$.

Secondly, we establish a rigorous connection between the
locally constructed error profiles and the global SIPG
approximation through a Fourier analysis,
avoiding the explicit eigenvalue and eigenvector
	expansions employed by Guo et al.~\cite{GuoZhongQiu2013}. Since the SIPG solution is coupled across
element interfaces, the cancellation of local leading error
terms alone does not guarantee superconvergence of the
global numerical solution. To overcome this difficulty,
we exploit the translation invariance of the periodic
triangulation and reduce the global discrete equations
to Fourier cell systems. Asymptotic expansions of these systems
yield uniform elementwise
expansions of the gradient error, whose leading terms are determined precisely by the local error profiles and whose remainders are of order O($h^{k+1}$).
Consequently, the identified point-direction pairs achieve O($h^{k+1}$) accuracy in the directional derivatives for sufficiently smooth periodic solutions.

Thirdly, a distinctive feature of this paper is its investigation of the
superconvergence of directional derivatives rather than gradients. Although there is an extensive literature on the superconvergence of finite element methods, including discontinuous Galerkin methods, previous studies have focused primarily on function values and gradients. To the best of our knowledge, no results are available on the superconvergence of directional derivatives, except for partial derivatives along the coordinate axes. In fact, we prove that natural superconvergence points for the gradient in SIPG do not exist on regularly patterned triangular meshes. We emphasize that, among the four common mesh patterns (the other three being Chevron, Union-Jack, and Criss-Cross), the regularly patterned triangular mesh exhibits the best superconvergence properties for the finite element method.

To conclude this introduction, we note that, to avoid cumbersome technical details, our theoretical analysis focuses on the periodic Poisson equation. Nevertheless, all of our superconvergence results extend to general second-order elliptic equations, as demonstrated by our numerical experiments.

\section{Preliminaries}\label{sec:problem}
Consider the mean-zero periodic
Poisson problem
\begin{equation}\label{eq:problem}
	-\Delta u=f\quad\text{in }\Omega,\qquad
	\int_\Omega u\,dx=0,
\end{equation}
where $\Omega=(0,1)^2$ and $f\in L^2(\Omega)$ has zero mean.

Let $h=1/N$ be the mesh size. Divide $\Omega$ into $N^2$ squares of side length $h$
and each square along its southwest--northeast diagonal to obtain
a regularly patterned triangular mesh. Throughout this paper, we refer
to each square as a cell and each triangle as an element.
The cells are indexed by $\ell\in\mathcal I_N=\{0,\ldots,N-1\}^2$,
with $h\ell$ as the lower-left vertex of cell $\ell$. For the analysis, we consider the reference cell
$[0,1]^2$, which consists of two reference triangles
\[
 T^-=\{(\xi,\eta):0\le\eta\le\xi\le1\},\qquad
 T^+=\{(\xi,\eta):0\le\xi\le\eta\le1\}.
\]
The corresponding triangular elements in cell $\ell$ are given by
\[
 K_{\ell,\tau}=h(\ell+T^\tau),\qquad \tau\in\{-,+\}.
\]
For any point $x\in K_{\ell,\tau}$, we write $x=h(\ell+p)$,
where $p=(\xi,\eta)\in T^\tau$ denotes the corresponding reference point.

Let $\mathcal T_h$ denote the triangulation and
$\mathcal E_h$ the set of all interfaces, including
periodic boundary edges. Let $H^s_{\mathrm{per}}(\Omega)$ denote
the periodic Sobolev space, and $P_k(K)$ be the
space of polynomials of total degree at most $k$ on $K$.
Define the mean-zero discontinuous finite element space
\begin{equation*}
	V_{h,0}^k
	=\left\{v\in L^2(\Omega):
	v|_K\in P_k(K)\quad\forall K\in\mathcal T_h,
	\quad (v,1)=0\right\},
\end{equation*}
where $(w,v)=\int_\Omega wv\,dx$ for real-valued functions. All derivatives of $v_h\in	V_{h,0}^k$ are taken on each element separately. For each interface $e\in\mathcal E_h$, fix a unit
normal $n_e$ directed from $K_1$ to $K_2$, and define
\[
[v]=v|_{K_1}-v|_{K_2},\qquad
\{\nabla v\}=\frac12
(\nabla v|_{K_1}+\nabla v|_{K_2}).
\]
Specifically, the SIPG method seeks $u_h\in V_{h,0}^k$ such that
\begin{equation}\label{eq:sipg}
	a_h(u_h,v_h)=(f,v_h)
	\qquad\forall v_h\in V_{h,0}^k,
\end{equation}
where the bilinear form $a_h(\cdot,\cdot)$ is defined by
\begin{align}
	a_h(w,v)
	={}&\sum_{K\in\mathcal T_h}
	\int_K\nabla w\cdot\nabla v\,dx
	-\sum_{e\in\mathcal E_h}\int_e
	\bigl(\{\nabla w\}\cdot n_e[v]
	+\{\nabla v\}\cdot n_e[w]\bigr)\,ds
	\notag\\
	&+\sum_{e\in\mathcal E_h}
	\frac{\sigma}{|e|}\int_e[w][v]\,ds,
	\label{eq:bilinear}
\end{align}
with the penalty parameter $\sigma>0$ and $|e|$ denoting the edge length. Since $(f,1)=0$ and $a_h(u_h,1)=0$, equation
	(2.2) also holds for arbitrary piecewise-$P_k$
	test functions.

Throughout the analysis, $C$ and $C_\sigma$ denote positive generic constants that may change from one estimate to the next.
They are independent of the mesh size, the exact solution, the Fourier frequency, the cell index, and the evaluation point.
They may depend on the polynomial degree; $C_\sigma$ may also depend on the fixed penalty $\sigma$.
The subscript in $O_\sigma(\cdot)$ indicates that the implied constant may depend on the fixed penalty parameter $\sigma$.

\section{Superconvergence points of
\texorpdfstring{$P_1$}{P1} elements}

In this section, we identify the directional derivative
superconvergence points of
\texorpdfstring{$P_1$}{P1} elements and establish their
superconvergence rigorously. Using the gradient error expansion,
a counterexample is constructed to prove that the universal gradient superconvergence points do not exist.

\subsection{Construction of the directional derivative
	superconvergence points}\label{sec:construction}
Let $I$ denote the $P_1$ nodal interpolation operator on the reference cell.
The interpolation error of any quadratic polynomial is a linear combination of the interpolation errors of the three monomials
\begin{equation*}
	q_1(\xi,\eta)=\xi^2,\qquad
	q_2(\xi,\eta)=\xi\eta,\qquad
	q_3(\xi,\eta)=\eta^2.
\end{equation*}
Let $r_j=q_j-Iq_j$ denote the interpolation errors.
Let $V_0$ be the periodic discontinuous piecewise-$P_1$ space on the
reference cell and $a_0$ the bilinear form (2.3) with $h=1$.
For $j=1,2,3$, define the correction function $z_j\in V_0/\mathbb R$ and the leading-order error profile $\psi_j$~by
\begin{equation}\label{eq:cell}
 a_0(z_j,v)=a_0(r_j,v)\quad\text{for every }v\in V_0,
 \qquad \psi_j=r_j-z_j.
\end{equation}

Let $\lambda_1,\ldots,\lambda_6$ be the local nodal basis functions defined by
\begin{equation}\label{eq:basis}
	\begin{aligned}
		(\lambda_1,\lambda_2,\lambda_3)
		&=(1-\xi,\xi-\eta,\eta)
		&&\text{on }T^-,\\
		(\lambda_4,\lambda_5,\lambda_6)
		&=(1-\eta,\xi,\eta-\xi)
		&&\text{on }T^+,
	\end{aligned}
\end{equation}
with each function extended by zero to the other
triangle. Expanding $z_j=\sum_{r=1}^6 Z_{rj}\lambda_r$ and testing \eqref{eq:cell} with $\lambda_i$, $i=1,\ldots,6$, we obtain the matrix system
\begin{equation}\label{eq:cell-matrix}
	A_\sigma Z=B,\qquad
	(A_\sigma)_{ir}=a_0(\lambda_r,\lambda_i),
	\qquad
	B_{ij}=a_0(r_j,\lambda_i).
\end{equation}

For simplicity, setting
$Z_{6j}=0$ for $j=1,2,3$, we get the specific expression
\begin{equation}\label{eq:Z}
 Z=\frac1{2L}\begin{pmatrix}
 -2(\sigma+2)&-3(\sigma+1)&2\\
 0&0&0\\
 2&-3(\sigma+1)&-2(\sigma+2)\\
 2&-3(\sigma+1)&-2(\sigma+2)\\
 -2(\sigma+2)&-3(\sigma+1)&2\\
 0&0&0
 \end{pmatrix},\qquad L=(\sigma+1)(\sigma+3).
\end{equation}
Due to the central symmetry, it suffices to consider $T^-$.
To eliminate the leading-order contributions
from all three quadratic monomials, we seek
a point $p\in T^-$ and a unit direction $t$
such that
\begin{equation*}
	t\cdot\grad_p\psi_j^-(p)=0,
	\qquad j=1,2,3,
\end{equation*}
where $t=(1,m)/\sqrt{1+m^2}$ and $m$ is the slope.
Using the coefficients in \eqref{eq:Z}, we eliminate $p=(\xi,\eta)$
from the three cancellation conditions to obtain
\begin{equation*}
	(m-1)\bigl(m^2-(\sigma^2-3)m+1\bigr)=0.
\end{equation*}
For $\sigma>3$, its three distinct roots are
\begin{equation}\label{eq:slopes}
	m_1=\frac{\sigma^2-3-\sqrt{(\sigma^2-3)^2-4}}{2},
	\qquad m_2=1,\qquad m_3=m_1^{-1}.
\end{equation}

The slopes $m_1,m_2,m_3$ correspond respectively
to the directional derivative
superconvergence points $p_1^\tau,p_2^\tau,p_3^\tau$,
where
\begin{equation}\label{eq:points}
	\begin{aligned}
		p_i^-&=
		\left(
		\frac12+\frac{\sigma+2+m_i}{2L},
		\frac12-\frac{\sigma+2+m_i^{-1}}{2L}
		\right),\\
		p_i^+&=(1,1)-p_i^-,
		\qquad i=1,2,3.
	\end{aligned}
\end{equation}

Figure~\ref{fig:p1-direction-points} shows the specific directional derivative
superconvergence points and directions when $\sigma=8$.
\begin{figure}[!htbp]
\centering
\resizebox{\linewidth}{!}{%
\begin{tikzpicture}[x=3.4cm,y=3.4cm,font=\scriptsize]
  \fill[black!5] (0,0)--(1,0)--(1,1)--cycle;
  \draw[black!65] (0,0) rectangle (1,1) (0,0)--(1,1);
  \node at (.10,.90) {$T^+$};
  \node at (.90,.10) {$T^-$};
  \pgfmathsetmacro{\largeSlope}{(61+sqrt(3717))/2}
  \foreach \i/\slope/\shade in {1/{1/\largeSlope}/black!95,2/1/black!72,3/\largeSlope/black!83}{
    \pgfmathsetmacro{\m}{\slope}
    \pgfmathsetmacro{\px}{.5+(10+\m)/198}
    \pgfmathsetmacro{\py}{.5-(10+1/\m)/198}
    \pgfmathsetmacro{\dx}{.115/sqrt(1+\m*\m)}
    \pgfmathsetmacro{\dy}{\m*\dx}
    \foreach \x/\y/\sign in {\px/\py/-,{1-\px}/{1-\py}/+}{
      \draw[->,>=stealth,thick,\shade] (\x,\y)--++(\dx,\dy);
      \fill[\shade] (\x,\y) circle[radius=1.3pt];
      \node[below left,inner sep=1pt] at (\x,\y) {$p_{\i}^{\sign}$};
    }
  }
  \begin{scope}[xshift=3.808cm,x=1cm,font=\footnotesize]
    \draw[line width=.6pt] (0,1)--(8.35,1) (0,0)--(8.35,0);
    \draw[line width=.3pt] (0,.75)--(8.35,.75);
    \foreach \x/\heading in {.19/i,1.65/p_i^-,4.34/p_i^+,7.04/t_i}
      \node at (\x,.875) {$\heading$};
    \foreach \row/\lo/\hi/\dir in {
      1/{(0.55059,0.14150)}/{(0.44941,0.85850)}/{(0.99987,0.01640)},
      2/{(0.55556,0.44444)}/{(0.44444,0.55556)}/{(1,1)/\sqrt{2}},
      3/{(0.85850,0.44941)}/{(0.14150,0.55059)}/{(0.01640,0.99987)}}{
      \pgfmathsetmacro{\rowY}{.875-.25*\row}
      \foreach \x/\entry in {.19/\row,1.65/\lo,4.34/\hi,7.04/\dir}
        \node at (\x,\rowY) {$\entry$};
    }
  \end{scope}
\end{tikzpicture}%
}
\caption{Directional superconvergence points and directions for $P_1$ SIPG at $\sigma=8$.}
\label{fig:p1-direction-points}
\end{figure}

\begin{remark}
	For \eqref{eq:slopes}--\eqref{eq:points}, as
	$\sigma\to\infty$, the three point--direction
	pairs on $T^-$ converge to
\begin{equation*}
	\begin{aligned}
		p_1^-&\to(1/2,0), & m_1&\to0,\\
		p_2^-&\to(1/2,1/2), & m_2&=1,\\
		p_3^-&\to(1,1/2), & m_3&\to+\infty.
	\end{aligned}
\end{equation*}
	The corresponding limits on $T^+$ are derived by
	central reflection. Thus, the limiting points
	are the midpoints of the three edges, with
	directions tangent to the respective edges.
At these edge midpoints, the tangential derivative is also
superconvergent for conforming linear triangular finite elements
on regular triangulations.
See, e.g.,~\cite{BabuskaEtAl1996,LinZhang2004}.
\end{remark}

\subsection{Analysis of the directional derivative superconvergence}\label{sec:analysis}

	The cell problems in Section~3.1 identify
	candidate directional superconvergence points
	through the local error profiles. To establish
	superconvergence for the global SIPG solution,
	we exploit the translation invariance of the
	periodic mesh and derive a uniform elementwise
	expansion of the gradient error by Fourier
	approach. We first establish coercivity and
	standard error estimates, then prove the
	directional superconvergence results.

To analyze the bilinear form $a_h$,
we introduce the following DG norm
\[
\norm v_*^2
=\sum_{K\in\mathcal T_h}\norm{\grad v}_{L^2(K)}^2
+\sum_{e\in\mathcal E_h}
\left(
\frac{1}{|e|}\norm{[v]}_{L^2(e)}^2
+|e|\norm{\{\grad v\}\cdot n_e}_{L^2(e)}^2
\right).
\]
The following error estimates are standard consequences of SIPG theory in \cite{ABCM2002}. We state them in the periodic mean-zero setting considered here, using the coercivity condition ($\sigma>3$) for the regularly patterned triangular mesh.
\begin{lemma}\label{lem:analysis-stability}
For $\sigma>3$ and $v_h\in V_{h,0}^1$, the following coercivity holds
\begin{equation}\label{eq:analysis-coercivity}
 a_h(v_h,v_h)\ge c_\sigma\norm{v_h}_*^2,
\end{equation}
where $	c_\sigma=\frac{\sigma-3}{4(\sigma+3)}>0.$
 For the mean-zero exact solution
$u\in H^2_{\rm per}(\Omega)$, we have the following error estimates
\begin{equation}\label{eq:analysis-ordinary}
 \norm{u-u_h}_*\le C_\sigma h|u|_{H^2(\Omega)},
 \qquad
 \norm{u-u_h}_{L^2(\Omega)}\le C_\sigma h^2|u|_{H^2(\Omega)}.
\end{equation}
\end{lemma}

\begin{proof}
Set $\alpha=(\sigma+3)/2$, then $3<\alpha<\sigma$.
	We first establish coercivity.
	Since $v_h$ is piecewise linear,
	its gradient is constant on each triangle.
	For any constant vector $g=(g_1,g_2)$
	on $K$, the geometry of the triangulation gives
	\[
	\begin{aligned}
		\sum_{e\subset\partial K}
		|e|^2|g\cdot n_e|^2
		&=h^2\left(
		g_1^2+g_2^2+(g_1-g_2)^2
		\right)\\
		&\le 3h^2|g|^2.
	\end{aligned}
	\]
	Since $|K|=h^2/2$, summing over the
	interfaces and using the inequality $\lvert(a+b)/2\rvert^2\le(\lvert a\rvert^2+\lvert b\rvert^2)/2$, we obtain
	\begin{equation}\label{eq:analysis-trace}
		\begin{aligned}
			\sum_{e\in\mathcal E_h}|e|
			\norm{\{\grad v_h\}\cdot n_e}_{L^2(e)}^2
			&\le\frac12
			\sum_{K\in\mathcal T_h}
			\sum_{e\subset\partial K}
			|e|^2
			|(\grad v_h)|_K\cdot n_e|^2\\
			&\le3
			\sum_{K\in\mathcal T_h}
			\norm{\grad v_h}_{L^2(K)}^2.
		\end{aligned}
	\end{equation}
		Moreover, we get the following estimate for the DG norm
	\[
	\begin{aligned}
		\norm{v_h}_*^2
		\le{}
		4\sum_K
		\norm{\grad v_h}_{L^2(K)}^2+\sum_e|e|^{-1}
		\norm{[v_h]}_{L^2(e)}^2.
	\end{aligned}
	\]

	By the Cauchy--Schwarz inequality and
	\eqref{eq:analysis-trace}, we have
\[
\begin{aligned}
  & 2\left|
    \sum_{e\in\mathcal E_h}
    \int_e\{\grad v_h\}\cdot n_e[v_h]\,ds
    \right|\\
  \le{}& 2\left(
    \sum_{e\in\mathcal E_h}|e|
    \norm{\{\grad v_h\}\cdot n_e}_{L^2(e)}^2
    \right)^{1/2}
    \left(
    \sum_{e\in\mathcal E_h}|e|^{-1}
    \norm{[v_h]}_{L^2(e)}^2
    \right)^{1/2}\\
  \le{}& 2\sqrt{3}
    \left(
    \sum_{K\in\mathcal T_h}
    \norm{\grad v_h}_{L^2(K)}^2
    \right)^{1/2}
    \left(
    \sum_{e\in\mathcal E_h}|e|^{-1}
    \norm{[v_h]}_{L^2(e)}^2
    \right)^{1/2}\\
  \le{}& \frac{3}{\alpha}
    \sum_{K\in\mathcal T_h}
    \norm{\grad v_h}_{L^2(K)}^2
    +\alpha
    \sum_{e\in\mathcal E_h}|e|^{-1}
    \norm{[v_h]}_{L^2(e)}^2,
\end{aligned}
\]
	where the last inequality comes from
	Young's inequality
	$2ab\le a^2/\alpha+\alpha b^2$. Thus the lower bound of bilinear form is given as follows
	\[
	\begin{aligned}
		a_h(v_h,v_h)\ge{}
		\left(1-\frac3\alpha\right)
		\sum_{K\in\mathcal T_h}
		\norm{\grad v_h}_{L^2(K)}^2+(\sigma-\alpha)
		\sum_{e\in\mathcal E_h}
		|e|^{-1}
		\norm{[v_h]}_{L^2(e)}^2,
	\end{aligned}
	\]
	where
	$1-\frac3\alpha>0$ and
	$\sigma-\alpha>0$.
	Hence the  coercivity \eqref{eq:analysis-coercivity}
	holds with $
	c_\sigma=\frac{\sigma-3}{4(\sigma+3)}>0.$

The error estimates follow from the standard
SIPG analysis of Arnold et al.~\cite{ABCM2002},
with modifications for the periodic
mean-zero setting. Let $I_h$ denote the continuous periodic $P_1$ nodal
interpolation operator on the global
periodic mesh and define $
\Pi_hv=I_hv-(I_hv,1).$
For $v\in H^2_{\mathrm{per}}(\Omega)$,
we have $\Pi_hv\in V_{h,0}^1$.
Standard interpolation estimates and the scaled trace inequality
\cite[Lemma~5]{NochettoVeeser} give
\[
\|v-\Pi_hv\|_*
\le Ch|v|_{H^2(\Omega)}.
\]
By coercivity, consistency, and Galerkin
orthogonality, the standard C\'ea-type
argument~\cite{Cea1964} yields $
\|u-u_h\|_*
\le C_\sigma h|u|_{H^2(\Omega)}.$

For the $L^2$ estimate, the symmetric SIPG
form is adjoint consistent.
The mean-zero periodic dual problem
$
-\Delta w=u-u_h
$
satisfies
$
\|w\|_{H^2(\Omega)}
\le C\|u-u_h\|_{L^2(\Omega)}.$
The standard Aubin--Nitsche argument
then gives
$
\|u-u_h\|_{L^2(\Omega)}
\le C_\sigma h^2|u|_{H^2(\Omega)}.$
\end{proof}

To connect the local correction functions constructed in
Section~\ref{sec:construction} with the error of the global SIPG solution,
we first consider a single Fourier mode and use translation invariance
to reduce the global discrete problem to a six-dimensional cell system.

Fix $\kappa\in2\pi\mathbb Z^2\setminus\{0\}$ and set
$\theta=h\kappa=(\theta_1,\theta_2)$.
Let $u_{h,\kappa}$ be the SIPG approximation to $u_\kappa(x)=e^{i\kappa\cdot x}$
with right-hand side $f_\kappa=|\kappa|^2u_\kappa$.
The  SIPG solution $u_{h,\kappa}$  has $6N^2$ degrees of freedom,
with six on each cell. For a single Fourier mode, it suffices to
determine the six degrees of freedom on cell $0$.
Indeed, for any $s\in\mathbb Z^2$, the right side satisfies
$f_\kappa(x+hs)=e^{i\theta\cdot s}f_\kappa(x)$.
By translation invariance, $u_{h,\kappa}(x+hs)$ and
$e^{i\theta\cdot s}u_{h,\kappa}$ therefore solve the same
mean-zero SIPG problem. Uniqueness gives
$
u_{h,\kappa}(x+hs)=e^{i\theta\cdot s}u_{h,\kappa}(x).
$ Thus, for $x=h(\ell+p)\in K_{\ell,\tau}$,
the SIPG solution and the nodal interpolant
have the following local representations
\begin{align}
	\label{rep1}
 (u_{h,\kappa}|_{K_{\ell,\tau}})(x)
 &=e^{i\theta\cdot\ell}\sum_{r=1}^6U_r(\theta)\lambda_r(p),\\\label{rep2}
 (I_hu_\kappa|_{K_{\ell,\tau}})(x)
 &=e^{i\theta\cdot\ell}\sum_{r=1}^6E_r(\theta)\lambda_r(p).
\end{align}
Here $U(\theta)=(U_1(\theta),\ldots,U_6(\theta))^T$ and $E(\theta)=(E_1(\theta),\ldots,E_6(\theta))^T$ are the local coefficient vectors of the SIPG solution and the nodal interpolant, respectively.
And $E_r(\theta)$ has the explicit expression $E_r(\theta)=e^{i\theta\cdot a_r}$, where $a_r$ is the node associated
with $\lambda_r$ in \eqref{eq:basis}: $a_1=a_4=(0,0), a_2=(1,0),
a_3=a_5=(1,1), a_6=(0,1).$
The following lemma estimates the difference between the coefficient vectors.

\begin{lemma}\label{lem:analysis-mode}
The SIPG and interpolation coefficient vectors satisfy
\begin{equation*}
 \norm{U(\theta)-E(\theta)}_2\le C_\sigma|\theta|^2.
\end{equation*}
\end{lemma}

\begin{proof}
	Let $M$ be the reference mass matrix defined by
	\[ M_{ij}=\int_{T^-\cup T^+}\lambda_j(p)\lambda_i(p)\,dp. \]
	Since the six basis functions are linearly independent,
	$M$ is symmetric positive definite.
	Using the local representations \eqref{rep1}--\eqref{rep2}, together with the change of variables
	$x=h(\ell+p)$ and $|e^{i\theta\cdot\ell}|=1$, we obtain
	\[
	\begin{aligned}
		\norm{u_{h,\kappa}-I_hu_\kappa}_{L^2(\Omega)}^2
		&=\sum_{\ell\in\mathcal I_N}\sum_{\tau\in\{-,+\}}
		\int_{K_{\ell,\tau}}
		|u_{h,\kappa}-I_hu_\kappa|^2\,dx\\
		&=h^2\sum_{\ell\in\mathcal I_N}\sum_{\tau\in\{-,+\}}
		\int_{T^\tau}
		\left|\sum_{r=1}^6(U_r-E_r)\lambda_r(p)\right|^2\,dp\\
		&=N^2h^2(U-E)^*M(U-E)\\
		&=(U-E)^*M(U-E).
	\end{aligned}
	\]
	By the inequality \eqref{eq:analysis-ordinary}, and the standard interpolation estimate, we obtain
	\[
	\begin{aligned}
		\norm{u_{h,\kappa}-I_hu_\kappa}_{L^2(\Omega)}
		&\le \norm{u_{h,\kappa}-u_\kappa}_{L^2(\Omega)}
		+\norm{u_\kappa-I_hu_\kappa}_{L^2(\Omega)}\\
		&\le C_\sigma h^2|u_\kappa|_{H^2(\Omega)}\\
		&\le C_\sigma h^2|\kappa|^2.
	\end{aligned}
	\]
	Since $M$ is positive definite, there exists a constant
	$c_M>0$, independent of $h$ and $\kappa$, such that
	\[
	c_M\norm{U-E}_2^2
	\le (U-E)^*M(U-E)
	\le C_\sigma^2 h^4|\kappa|^4.
	\]
	Taking square roots and using $\theta=h\kappa$ gives the stated estimate.
\end{proof}

However, Lemma~\ref{lem:analysis-mode} only provides a bound for the difference
between the SIPG and interpolation coefficient vectors,
but does not identify the leading-order term of the global error.
We now aim to show that the leading-order error of
the global SIPG solution is characterized by the local
error profiles constructed in Section 3.1.

A test function supported on cell \(\ell\) couples only to trial functions on that cell and its four edge neighbors. Hence the only cell shifts that enter the equations for cell \(\ell\) are \(s\in\mathcal S=\{(0,0),(\pm1,0),(0,\pm1)\}\).
 By translation invariance, the coupling matrices are
independent of the cell index. Let $K_s$ denote the
reference SIPG coupling matrix with entries
$(K_s)_{ij}=a_h(\lambda_{j,s},\lambda_{i,0})$,
where $\lambda_{i,s}$ is the $i$th local DG basis
function on the cell displaced by $s\in\mathcal S$.
For fixed $\sigma$, the matrices $K_s$ depend only
on the cell shift $s$.
Substituting \eqref{rep1} into the discrete equations \eqref{eq:sipg} gives
\begin{align}\label{scell}
	\sum_{s\in\mathcal S}
	K_s e^{i\theta\cdot(\ell+s)}U(\theta)
	=e^{i\theta\cdot\ell}b(\theta),
\end{align}
where $b(\theta)=(b_1(\theta),\ldots,b_6(\theta))^T$
with $
b_r(\theta)=|\theta|^2
\int_{T_r}e^{i\theta\cdot p}\lambda_r(p)\,dp,$
and $T_r=T^-$ for $r=1,2,3$ and
$T_r=T^+$ for $r=4,5,6$.
Canceling the common factor $e^{i\theta\cdot\ell}$ in \eqref{scell}
gives the six-dimensional Fourier cell system of the global SIPG equations \eqref{eq:sipg}
\begin{equation*}
	A(\theta)U(\theta)=b(\theta),
	\qquad
	A(\theta)=\sum_{s\in\mathcal S}
	e^{i\theta\cdot s}K_s.
\end{equation*}
Here $A(\theta)$ is the Fourier cell matrix on the reference cell, accounting for its coupling with neighboring cells in the global SIPG system.
Setting $\theta=0$ recovers the cell matrix
$A_\sigma$ defined in \eqref{eq:cell-matrix}, namely,
$A_0:=A(0)=\sum_{s\in\mathcal S}K_s=A_\sigma$.
Hence, the following estimate holds
\begin{align}
	\|A(\theta)-A_0\|
	&=\left\|\sum_{s\in\mathcal S}
	(e^{i\theta\cdot s}-1)K_s\right\|\notag\\
	&\le\sum_{s\in\mathcal S}
	|e^{i\theta\cdot s}-1|\|K_s\|\notag\\
	&\le|\theta|\sum_{s\in\mathcal S}
	|s|\|K_s\|.
	\label{eq:analysis-symbol-near-zero}
\end{align}

We will show that the leading-order term of
$U(\theta)-E(\theta)$ is determined by the correction
coefficients $Z_j$, up to an additive constant.
Since this constant disappears upon differentiation,
the local error profiles $\psi_j$ determine the
leading term of the gradient error of the global
SIPG solution. The following theorem establishes
this connection.

\begin{theorem}\label{thm:analysis-gradient-expansion}
For every mean-zero $u\in H^5_{\rm per}(\Omega)$, the elementwise gradient error admits
the following expansion
\begin{align}
 &\grad(u-u_h)|_{K_{\ell,\tau}}(h(\ell+p))\notag\\
 &\quad=h\left\{
 \tfrac12u_{xx}(h\ell)\grad_p\psi_1^\tau(p)
 +u_{xy}(h\ell)\grad_p\psi_2^\tau(p)
 +\tfrac12u_{yy}(h\ell)\grad_p\psi_3^\tau(p)
 \right\}+R_{h,\ell}^\tau(p),
 \label{eq:analysis-gradient-expansion}
\end{align}
where
\begin{equation}\label{eq:analysis-uniform-remainder}
 \max_{\ell,\tau}\sup_{p\in\overline{T^\tau}}
 \norm{R_{h,\ell}^\tau(p)}_{\mathbb R^2}
 \le C_\sigma h^2\norm{u}_{H^5(\Omega)}.
\end{equation}

\end{theorem}

\begin{proof}

\emph{Step 1. Error decomposition and Fourier representation.}
	We first consider a single Fourier mode
	$u_\kappa(x)=e^{i\kappa\cdot x}$ as in
	Lemma~\ref{lem:analysis-mode}, and set
	$\theta=h\kappa$. Suppose $|\theta|\le1$ and write the discrete correction
	$\delta=U(\theta)-E(\theta)$.
Let $e_\theta(p)=e^{i\theta\cdot p}-I(e^{i\theta\cdot p})$ denote the nodal interpolation error of the full Fourier mode on the reference cell.
Writing $x=h(\ell+p)$ and factoring out the common phase $e^{i\theta\cdot\ell}$,
we obtain the following error decomposition on the reference cell
\begin{align}\label{decom1}
\underbrace{
	e^{i\theta\cdot p}
	-\sum_{r=1}^6U_r(\theta)\lambda_r(p)
}_{u_\kappa-u_{h,\kappa}}
=
\underbrace{e_\theta(p)}_{u_\kappa-I_hu_\kappa}
-
\underbrace{
	\sum_{r=1}^6\delta_r\lambda_r(p)
}_{u_{h,\kappa}-I_hu_\kappa}.
\end{align}
We seek the quadratic terms on the
right-hand side of \eqref{decom1}. To estimate the discrete
correction $\delta$, we test the global SIPG equation \eqref{eq:sipg} with each of the six
basis functions $\lambda_{i,0}$ on cell $0$. By SIPG consistency,
$
 a_h(u_\kappa,\lambda_{i,0})=(f_\kappa,\lambda_{i,0}),$ which yields
\begin{align}\label{dec1}
 a_h(u_\kappa-I_hu_\kappa,\lambda_{i,0})
 =(f_\kappa,\lambda_{i,0})-a_h(I_hu_\kappa,\lambda_{i,0}).
\end{align}
The test function $\lambda_{i,0}$ couples only to trial functions on the
cells indexed by $s\in\mathcal S$. On each such cell, the nodal interpolation
error is $e^{i\theta\cdot s}e_\theta(p)$ in local coordinates.
For a piecewise smooth function $w$ on the reference cell
and $s\in\mathcal S$, define $w_s$ on cell $s$ by
\[
 w_s(h(s+p))=w(p),\qquad p\in[0,1]^2,
\]
and extend it by zero to the remaining cells.
In reference coordinates, define
the discrete residual operator $\mathcal R_\theta$ by
\[
 \mathcal R_\theta(w)_i
 =\sum_{s\in\mathcal S}e^{i\theta\cdot s}a_h(w_s,\lambda_{i,0}),
 \qquad i=1,\ldots,6.
\]
The three terms in \eqref{dec1} therefore have the Fourier representations
\[
\begin{aligned}
 (f_\kappa,\lambda_{i,0})
 &=h^2|\kappa|^2\int_{T_i}e^{i\theta\cdot p}\lambda_i(p)\,dp
   =b_i(\theta),\\
 a_h(I_hu_\kappa,\lambda_{i,0})
 &=\sum_{s\in\mathcal S}e^{i\theta\cdot s}
     \sum_{j=1}^6(K_s)_{ij}E_j(\theta)
   =(A(\theta)E(\theta))_i,\\
 a_h(u_\kappa-I_hu_\kappa,\lambda_{i,0})
 &=\sum_{s\in\mathcal S}e^{i\theta\cdot s}
     a_h((e_\theta)_s,\lambda_{i,0})
   =\mathcal R_\theta(e_\theta)_i .
\end{aligned}
\]
Using $A(\theta)U(\theta)=b(\theta)$ and $\delta=U(\theta)-E(\theta)$, we obtain the residual equation
\[
 A(\theta)\delta=b(\theta)-A(\theta)E(\theta)=\mathcal R_\theta(e_\theta).
\]

\emph{Step 2. Quadratic approximation of the interpolation error.}
We identify the leading term of the interpolation error $e_\theta$
for \(|\theta|\le1\). The quadratic term in the Taylor expansion of
$e^{i\theta\cdot p}$ is $-\tfrac12(\theta\cdot p)^2,$ denoted by $q_\theta(p)$.
Since nodal interpolation is exact on $P_1$, the constant and
linear terms contribute no interpolation error. Thus the quadratic
term in $e_\theta$ is
	\[
	r_\theta:=q_\theta-Iq_\theta
	=-\frac12\theta_1^2r_1
	-\theta_1\theta_2r_2
	-\frac12\theta_2^2r_3.
	\]

Next we will illustrate that the interpolation error $e_\theta$ differs from its quadratic approximation $r_\theta$ by $O(|\theta|^3)$ in the $W^{1,\infty}$ norm. Denote the third-order Taylor remainder by
\[
 \mathrm{RE}_\theta(p)=e^{i\theta\cdot p}-1-i\theta\cdot p
                 +\tfrac12(\theta\cdot p)^2.
\] Then
$|\mathrm{RE}_\theta(p)|\le\tfrac16|\theta\cdot p|^3\le C|\theta|^3$.
By Taylor's theorem, we have
\begin{align*}
	|\nabla_p\mathrm{RE}_\theta(p)|
	&=|\theta|
	|e^{i\theta\cdot p}-1-i\theta\cdot p|\\
	&\le \frac12|\theta|\,|\theta\cdot p|^2
	\le C|\theta|^3,
\end{align*}
which means
$\|\mathrm{RE}_\theta\|_{W^{1,\infty}(T^\tau)}
\le C|\theta|^3$.

Since nodal interpolation reproduces
affine functions, we have
$e_\theta-r_\theta=\mathrm{RE}_\theta-I\mathrm{RE}_\theta$.
On each fixed reference triangle,
the nodal basis functions and their
gradients are uniformly bounded.
Consequently, $
	\|I\mathrm{RE}_\theta\|_{W^{1,\infty}(T^\tau)}
	\le C\|\mathrm{RE}_\theta\|_{L^\infty(T^\tau)}\le C|\theta|^3,$
which yields
\begin{align}\label{est1}
	\|e_\theta-r_\theta\|_{W^{1,\infty}(T^\tau)}
	&\le
	\|\mathrm{RE}_\theta\|_{W^{1,\infty}(T^\tau)}
	+\|I\mathrm{RE}_\theta\|_{W^{1,\infty}(T^\tau)}\nonumber\\
	&\le C|\theta|^3.
\end{align}

Moreover, since
$|q_\theta(p)|\le C|\theta|^2$
and
$|\nabla_pq_\theta(p)|\le C|\theta|^2$,
the same interpolation bound gives $
	\|r_\theta\|_{W^{1,\infty}(T^\tau)}
	=\|q_\theta-Iq_\theta\|_{W^{1,\infty}(T^\tau)}\le C|\theta|^2.$
Therefore, for $|\theta|\le1$,
\begin{align}\label{est2}
	\|e_\theta\|_{W^{1,\infty}(T^\tau)}
	&\le
	\|e_\theta-r_\theta\|_{W^{1,\infty}(T^\tau)}
	+\|r_\theta\|_{W^{1,\infty}(T^\tau)}\nonumber\\
	&\le C(|\theta|^3+|\theta|^2)\nonumber\\
	&\le C|\theta|^2.
\end{align}

On cell $s$, the nodal interpolation error for the Fourier mode is
$e^{i\theta\cdot s}e_\theta$ in local coordinates.
By \eqref{est1}--\eqref{est2} and $|e^{i\theta\cdot s}-1|\le |s||\theta|$, we
have
\begin{align}
  & \max_{s\in\mathcal S}\max_{\tau\in\{-,+\}}
    \|e^{i\theta\cdot s}e_\theta-r_\theta\|_{W^{1,\infty}(T^\tau)}\notag\\*
  \le{}& \max_\tau\|e_\theta-r_\theta\|_{W^{1,\infty}(T^\tau)}
    +\max_{s\in\mathcal S}|e^{i\theta\cdot s}-1|\,
    \max_\tau\|e_\theta\|_{W^{1,\infty}(T^\tau)}\notag\\*
  \le{}& C|\theta|^3+|\theta|\,C|\theta|^2\notag\\*
  \le{}& C|\theta|^3.\label{step2est}
\end{align}

\emph{Step 3. The residual estimate.}
By the definition of the residual operator, we get
\[
 \bigl(\mathcal R_\theta(e_\theta)-\mathcal R_0(r_\theta)\bigr)_i
 =\sum_{s\in\mathcal S}
   a_h\bigl((e^{i\theta\cdot s}e_\theta-r_\theta)_s,\lambda_{i,0}\bigr).
\]
For $w$ smooth on each closed reference triangle, the volume and edge
integrals defining each summand involve only $w$ and its first derivatives
against fixed basis functions and their derivatives. Hence, in reference coordinates,
\[
 |a_h(w_s,\lambda_{i,0})|
 \le C_\sigma\max_{\tau\in\{-,+\}}\|w\|_{W^{1,\infty}(T^\tau)}.
\]
Applying this bound and the estimate \eqref{step2est} from Step 2,
we obtain
\begin{align*}
	\left|\mathcal R_\theta(e_\theta)_i
	-\mathcal R_0(r_\theta)_i\right|
	&\le C_\sigma\sum_{s\in\mathcal S}
	\|e^{i\theta\cdot s}e_\theta-r_\theta
	\|_{W^{1,\infty}(T^-\cup T^+)}\\
	&\le C_\sigma|\theta|^3.
\end{align*}
Since the residual has six components, it follows that $
\|\mathcal R_\theta(e_\theta)
-\mathcal R_0(r_\theta)\|
\le C_\sigma|\theta|^3.$

To identify $\mathcal R_0(r_\theta)$, note that for any cell shift $s\in\mathbb Z^2$,
\[
q_\theta(p+s)-q_\theta(p)
=-(\theta\cdot s)(\theta\cdot p)-\tfrac12(\theta\cdot s)^2\in P_1.
\]
Since nodal interpolation commutes with mesh translations and reproduces $P_1$,
\[
\begin{aligned}
	r_\theta(p+s)-r_\theta(p)
	&=(\mathrm{Id}-I)
	\bigl(q_\theta(p+s)-q_\theta(p)\bigr)=0.
\end{aligned}
\] Thus $r_\theta$ has the same local
representation on every translated cell. By the preceding translation-invariance property and the fact that all phase factors in $\mathcal R_0$ are one, its $i$th
	component is given by $
	\mathcal R_0(r_\theta)_i=a_0(r_\theta,\lambda_i).
	$
 Define $
Z_\theta
=-\frac12\theta_1^2Z_1
-\theta_1\theta_2Z_2
-\frac12\theta_2^2Z_3,$
where $Z_j$ denotes column $j$ of
\eqref{eq:Z}.	By the local correction equations
	\eqref{eq:cell}, we get
	\[
	\begin{pmatrix}
		a_0(r_\theta,\lambda_1)\\
		\vdots\\
		a_0(r_\theta,\lambda_6)
	\end{pmatrix}
	=A_0Z_\theta.
	\]
	Therefore, we have
	\begin{equation}\label{eq:analysis-residual-expansion}
		b(\theta)-A(\theta)E(\theta)
		=\mathcal R_\theta(e_\theta)
		=\mathcal R_0(r_\theta)
		+O_\sigma(|\theta|^3)=A_0Z_\theta+\rho(\theta),
	\end{equation}
where
 	$
 \norm{\rho(\theta)}
 \le C_\sigma|\theta|^3.$

\emph{Step 4. Identification of the leading gradient error.}
We compare the coefficient error $\delta$ with the cell correction $Z_\theta$.
Using $A(\theta)\delta=b(\theta)-A(\theta)E(\theta)$ and
\eqref{eq:analysis-residual-expansion}, we obtain
\[
 A_0(\delta-Z_\theta)
 =\rho(\theta)+(A_0-A(\theta))\delta.
\]
By \eqref{eq:analysis-symbol-near-zero} and Lemma~\ref{lem:analysis-mode},
\[
 \|(A_0-A(\theta))\delta\|
 \le |\theta|\left(\sum_{\ell\in\mathcal S}|\ell|\,\|K_\ell\|\right)\|\delta\|
 \le C_\sigma\left(\sum_{\ell\in\mathcal S}|\ell|\,\|K_\ell\|\right)|\theta|^3.
\]
Combining this with the bound for $\rho(\theta)$ and absorbing the fixed constants gives
\[
 \|A_0(\delta-Z_\theta)\|\le C_\sigma|\theta|^3.
\]

Let $\one=(1,\ldots,1)^T$ and let $\Pi$ be the orthogonal projection onto
$\one^\perp=\{V\in\mathbb C^6:\sum_{r=1}^6V_r=0\}$.
By symmetry and Lemma~\ref{lem:analysis-stability},
$A_0$ has kernel $\operatorname{span}\{\one\}$ and is positive definite on $\one^\perp$.
Applying its inverse on this subspace gives
\begin{equation*}
 \|\Pi(\delta-Z_\theta)\|\le C_\sigma|\theta|^3.
\end{equation*}
On either triangle, $\sum_r\lambda_r=1$. Hence the component along $\one$
contributes a constant, and the bounded reference basis gradients yield
\[
 \sup_{p\in\overline{T^\tau}}
 \left|\grad_p\sum_{r=1}^6
       \bigl(\delta_r-(Z_\theta)_r\bigr)\lambda_r(p)\right|
 \le C\|\Pi(\delta-Z_\theta)\|
 \le C_\sigma|\theta|^3.
\]

We now return to the error decomposition at the start of the proof.
Since $e_\theta=r_\theta+O(|\theta|^3)$ in the elementwise
$W^{1,\infty}$ norm, the preceding estimate gives
\[
 \grad_p\left(e^{i\theta\cdot p}-\sum_rU_r(\theta)\lambda_r(p)\right)
 =\grad_p\left(r_\theta-\sum_r(Z_\theta)_r\lambda_r(p)\right)
   +O_\sigma(|\theta|^3).
\]
The definitions of $r_\theta$, $Z_\theta$, and $\psi_j=r_j-z_j$ therefore imply
\begin{align*}
 &\grad_p\left(e^{i\theta\cdot p}
                -\sum_{r=1}^6U_r(\theta)\lambda_r(p)\right)\\
 &\quad=-\tfrac12\theta_1^2\grad_p\psi_1^\tau(p)
         -\theta_1\theta_2\grad_p\psi_2^\tau(p)
         -\tfrac12\theta_2^2\grad_p\psi_3^\tau(p)
         +O_\sigma(|\theta|^3),
\end{align*}
uniformly for $p\in\overline{T^\tau}$. Since $x=h(\ell+p)$, we have $\grad_x=h^{-1}\grad_p$.
	Restoring the cell phase $e^{i\theta\cdot\ell}$ then yields
	the gradient error expansion on $K_{\ell,\tau}$,
	with a remainder of order
	$O_\sigma(h^{-1}|\theta|^3)=O_\sigma(h^2|\kappa|^3)$.
The identity
$
 -h^{-1}\theta_i\theta_j e^{i\theta\cdot\ell}
 =h\,\partial_{ij}u_\kappa(h\ell)$
identifies the leading term with that in \eqref{eq:analysis-gradient-expansion}.

\emph{Step 5. Extension of the remainder bound to high frequencies.}
For $|\theta|>1$, Lemma~\ref{lem:analysis-mode} and $|E_r(\theta)|=1$ give
$\|U(\theta)\|\le C_\sigma(1+|\theta|^2)$.
Since the reference basis gradients are bounded,
\begin{equation*}
 |\grad(u_\kappa-u_{h,\kappa})|
 \le|\kappa|+C_\sigma h^{-1}(1+|\theta|^2)
 \le C_\sigma h^2|\kappa|^3.
\end{equation*}
The last inequality uses $|\theta|=h|\kappa|>1$.
The proposed leading term in \eqref{eq:analysis-gradient-expansion}
is bounded by $C_\sigma h|\kappa|^2$, which is also at most
$C_\sigma h^2|\kappa|^3$ in this range.
Subtracting this term from the actual gradient error gives the same remainder
bound as in Step 4.

\emph{Step 6. Summation over Fourier modes.}
For a mean-zero trigonometric polynomial
$u=\sum_{\kappa\ne0}\widehat u_\kappa u_\kappa$,
linearity of the SIPG method allows us to sum the single-mode expansions
from Steps 4 and 5. The leading terms sum to the Hessian terms in
\eqref{eq:analysis-gradient-expansion}, and the remainder satisfies
\[
 \max_{\ell,\tau}\sup_{p\in\overline{T^\tau}}|R_{h,\ell}^\tau(p)|
 \le C_\sigma h^2\sum_{\kappa\ne0}|\kappa|^3|\widehat u_\kappa|
 \le C_\sigma h^2\|u\|_{H^5(\Omega)},
\]
where the last inequality follows from Cauchy--Schwarz and
$\sum_{\kappa\ne0}|\kappa|^6(1+|\kappa|^2)^{-5}<\infty$.
For general mean-zero $u\in H^5_{\rm per}(\Omega)$, its Fourier truncations
converge to $u$ in $H^5(\Omega)$ \cite[sec.~2.2]{ShenTangWang2011}
and hence in $C^2(\overline\Omega)$ by Sobolev embedding.
For each fixed $h$, continuity of the discrete solution operator also gives
uniform convergence of the elementwise discrete gradients.
Taking the limit in the expansions for the Fourier truncations proves \eqref{eq:analysis-gradient-expansion}
and \eqref{eq:analysis-uniform-remainder}.
\end{proof}

\begin{remark}
The regularity assumption $u\in H_{\rm per}^5(\Omega)$
in Theorem~\ref{thm:analysis-gradient-expansion}
is not expected to be optimal.
While the standard energy and $L^2$ error estimates
for linear SIPG elements require only $H^2$ regularity,
the higher regularity is imposed for the purposes of
our Fourier-based analysis. Specifically, we approximate
general periodic solutions by Fourier truncations and
sum the single-mode remainders to obtain a uniform
pointwise error expansion; see \cite{ShenTangWang2011}.
We do not pursue the optimal regularity requirement here.
\end{remark}

Now we have already proven that
the leading term of the global gradient error is
determined by the local error profiles constructed
in Section 3.1. At each point--direction pair found there,
the component of this leading term along the corresponding direction vanishes, yielding
second-order directional derivative superconvergence.
The following theorem establishes this result and
proves that no other fixed point-direction pairs
have the same property for all smooth periodic solutions.
\begin{theorem}\label{thm:directional}
	Suppose that $u\in
	H^5_{\mathrm{per}}(\Omega)$ is the mean-zero
	solution of \eqref{eq:problem}, and $u_h$
	is the SIPG approximation defined by
	\eqref{eq:sipg}.
	Then we have the following estimate for the slope in \eqref{eq:slopes} and the corresponding points in \eqref{eq:points}
	\begin{equation}\label{eq:directional-estimate}
		\max_{\ell\in\mathcal I_N,\,\tau\in\{-,+\}}
		\abs{t\cdot\nabla(u-u_h)|_{K_{\ell,\tau}}
			\bigl(h(\ell+p^\tau(m))\bigr)}
		\le C_\sigma h^2\norm{u}_{H^5},
	\end{equation}
	where $C_\sigma>0$ depends only on $\sigma$.
	Moreover, these three point-direction pairs
	are the only ones admitting universal
	directional derivative superconvergence.

\end{theorem}

\begin{proof}

	For each slope $m$ in \eqref{eq:slopes}, the corresponding
	points $p^\tau(m)$ constructed in Section 3.1 satisfy $
	t\cdot\grad_p\psi_j^\tau(p^\tau(m))=0,$ for $
	 j=1,2,3,\,\tau\in\{-,+\}.$
	Taking the scalar product of \eqref{eq:analysis-gradient-expansion} with $t$
	at $p^\tau(m)$ eliminates all three terms of order $h$ in the directional error.
	Since $|t|=1$, the uniform bound on the remainder gives
	\eqref{eq:directional-estimate}.

	We next show that no other fixed point-direction pair
	can yield directional derivative superconvergence
	for every smooth periodic solution.
	Suppose that a fixed point $p\in T^\tau$ and a fixed
	unit direction $t$ satisfy $
	t\cdot\nabla(u-u_h)|_{K_{0,\tau}}(hp)=o(h)$
	for every smooth periodic solution $u$.
	By \eqref{eq:analysis-gradient-expansion}, we get
	\[
	\begin{aligned}
		t\cdot\nabla(u-u_h)|_{K_{0,\tau}}(hp)
		=h\bigg[
		\frac12u_{xx}(0)c_1
		+u_{xy}(0)c_2
		+\frac12u_{yy}(0)c_3
		\bigg]+O(h^2),
	\end{aligned}
	\]
	where $c_j=t\cdot\grad_p\psi_j^\tau(p)$.
	Thus the expression multiplying $h$ must vanish
	for every possible Hessian $D^2u(0)$.

	To see that this forces all three coefficients
	to vanish, consider the smooth mean-zero periodic
	solutions
	$\cos(2\pi x)$, $\cos(2\pi y)$, and
	$\cos(2\pi(x+y))$.
	The first two functions give $c_1=0$ and $c_3=0$,
	respectively, while the third then gives $c_2=0$.
	Hence every universal point-direction pair must satisfy
	\[
	t\cdot\grad_p\psi_j^\tau(p)=0,
	\qquad j=1,2,3.
	\]

	It remains to determine all solutions of these
	cancellation conditions. From \eqref{eq:Z},
	$\partial_\xi\psi_3^-=1/L$ and
	$\partial_\eta\psi_1^-=-1/L$, so neither the
	horizontal nor the vertical direction is admissible, which completes the proof.
\end{proof}

\subsection{Nonexistence of universal superconvergence points for gradients}

Although directional derivative superconvergence occurs at the point--direction pairs identified above, the full gradient does not admit universal superconvergence points. We demonstrate this by constructing a smooth periodic solution for which the gradient error remains of order $h$ at every point of cell $0$.
\begin{theorem}
	\label{thm:full-gradient-counterexample}
	Let $\sigma>3$. Take the exact solution $u$ and the corresponding right-hand side $f=-\Delta u$ given by
	\begin{equation}\label{eq:gradient-counter-solution}
		u(x,y)=\cos(2\pi y),
		\qquad
		f(x,y)=4\pi^2\cos(2\pi y).
	\end{equation}
	Let $u_h$ be the corresponding SIPG solution
	defined by \eqref{eq:sipg}. Then, for all
	sufficiently small $h=1/N$, the gradient error satisfies the following lower bound at every point
	\begin{equation}\label{eq:gradient-counter-lower}
		\inf_{\tau\in\{-,+\}}\ \inf_{p\in\overline{T^\tau}}
		\norm{\grad e_h^\tau(hp)}_{\mathbb R^2}
		\ge \frac{\pi^2}{L}h,
	\end{equation}
	where $e_h^\tau=(u-u_h)|_{K_{0,\tau}}$.
\end{theorem}

\begin{proof}
	For the solution \eqref{eq:gradient-counter-solution},
	the Hessian at the origin satisfies
	$u_{xx}(0)=u_{xy}(0)=0$ and
	$u_{yy}(0)=-4\pi^2$.
	By Theorem~\ref{thm:analysis-gradient-expansion},
	the gradient error on either element of cell $0$ satisfies
	\[
	\grad e_h^\tau(hp)
	=-2\pi^2h\grad_p\psi_3^\tau(p)
	+O_\sigma(h^2),
	\]
	uniformly for $p\in\overline{T^\tau}$.

	From \eqref{eq:Z}, we have
	$\partial_\xi\psi_3^-=1/L$, while central
	symmetry gives $\partial_\xi\psi_3^+=-1/L$.
Taking the \(x\)-component gives
	\begin{equation*}
		\begin{aligned}
			\partial_x e_h^-(hp)
			&=-\frac{2\pi^2}{L}h+O_\sigma(h^2),
			&&p\in\overline{T^-},\\
			\partial_x e_h^+(hp)
			&=\frac{2\pi^2}{L}h+O_\sigma(h^2),
			&&p\in\overline{T^+}.
		\end{aligned}
	\end{equation*}

	Thus, there exists $M_\sigma>0$, independent
	of $h$ and $p$, such that
	\[
	\begin{aligned}
		\norm{\grad e_h^\tau(hp)}_{\mathbb R^2}
		&\ge \abs{\partial_x e_h^\tau(hp)}\\
		&\ge \frac{2\pi^2}{L}h-M_\sigma h^2\\
		&\ge \frac{\pi^2}{L}h
	\end{aligned}
	\]
	for all sufficiently small $h$, where the last
	inequality follows by choosing
	$M_\sigma h\le\pi^2/L$.
	This proves \eqref{eq:gradient-counter-lower}.
\end{proof}

\section{Superconvergence points of quadratic elements}
For $P_2$ elements, the leading directional derivative error depends on four cubic profiles. To eliminate the leading-order error, the directional derivatives of all cubic profiles must vanish simultaneously.

\subsection{Construction of the directional derivative superconvergence points}\label{sec:p2-construction}
Let $I_2$ denote quadratic nodal interpolation and set the four cubic monomials and their interpolation errors as
\begin{align*}
 (q_1,q_2,q_3,q_4)=(\xi^3,\xi^2\eta,\xi\eta^2,\eta^3),\qquad r_j=q_j-I_2q_j.
\end{align*}
As in the $P_1$ case, the interpolation errors $r_j$ are translation-invariant.

On each triangle, order the three vertices as in \eqref{eq:basis}, followed by the midpoints of the three edges. Number the six nodes on $T^-$ first. Let $\phi_1,\ldots,\phi_{12}$ be the corresponding local nodal basis on $T^-\cup T^+$.
As in the $P_1$ case, let
$A_{ab}=a_0(\phi_b,\phi_a)$ and
$B_{aj}=a_0(r_j,\phi_a)$, where
$a,b=1,\ldots,12$ and $j=1,\ldots,4$.
The correction functions $z_j$ are given by
\begin{equation*}
	z_j=\sum_{a=1}^{12}Z_{aj}\phi_a,
	\qquad AZ=B,
\end{equation*}
where $Z_{12,j}=0$ fixes the additive constant
for each $j$.
The leading-order error profiles are then defined by
\begin{equation*}
	\psi_j=r_j-z_j,\qquad j=1,\ldots,4.
\end{equation*}
On $T^-$, the four cubic contributions vanish
in the direction $t$ at a point $p$ when
\begin{equation}\label{p2cha}
	t\cdot\nabla_p\psi_j^-(p)=0,
	\qquad j=1,\ldots,4.
\end{equation}

Central reflection gives the corresponding point on $T^+$.

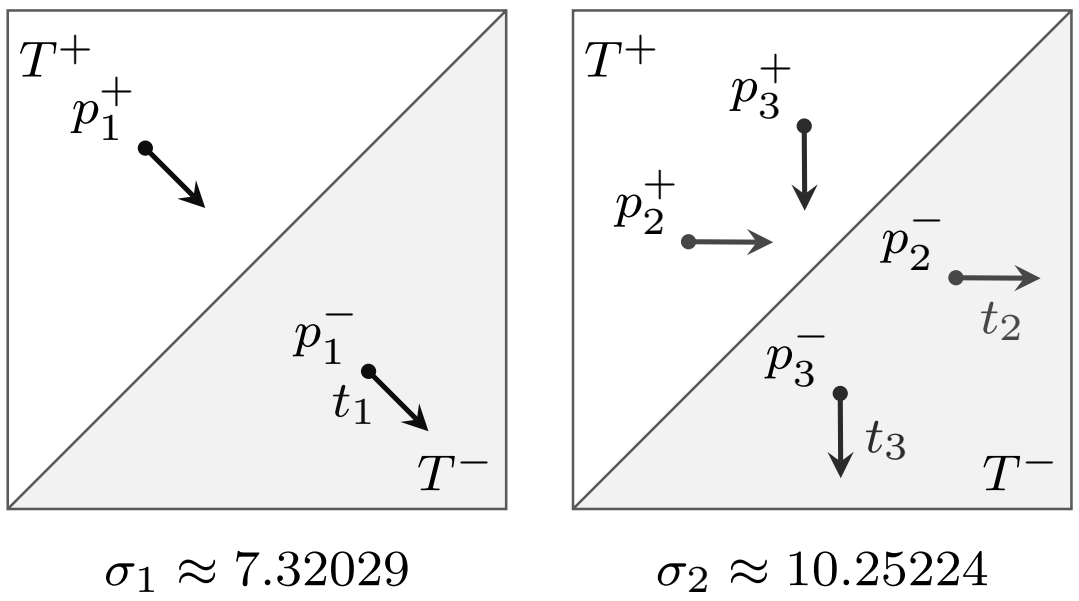
\begin{figure}[!htbp]
\centering
\begin{minipage}[t]{0.48\linewidth}
\vspace{0pt}
\centering
\resizebox{\linewidth}{!}{%
\begin{tikzpicture}[x=2.76cm,y=2.76cm,font=\scriptsize]
  \foreach \offset/\s/\penaltyvalue in {0/1/7.32029,3.13/2/10.25224}{
    \begin{scope}[xshift=\offset cm]
      \fill[black!5] (0,0)--(1,0)--(1,1)--cycle;
      \draw[black!65] (0,0) rectangle (1,1) (0,0)--(1,1);
      \node at (0.10,0.91) {$T^+$};
      \node at (0.90,0.08) {$T^-$};
      \node[below=3pt] at (0.5,0) {$\sigma_{\s}\approx\penaltyvalue$};
    \end{scope}
  }
  \foreach \i/\offset/\px/\py/\tx/\ty/\shade/\side in {
    1/0/0.723901/0.276099/0.707107/-0.707107/black!95/left,
    2/3.13/0.768224/0.463878/0.999981/-0.006185/black!72/below,
    3/3.13/0.536122/0.231776/0.006185/-0.999981/black!83/right}{
    \begin{scope}[xshift=\offset cm]
      \foreach \x/\y/\sign in {\px/\py/-,{1-\px}/{1-\py}/+}{
        \draw[->,>=stealth,thick,\shade] (\x,\y)--++({0.17*\tx},{0.17*\ty});
        \fill[\shade] (\x,\y) circle[radius=1.2pt];
        \node[above left,inner sep=1pt] at (\x,\y) {$p_{\i}^{\sign}$};
      }
      \node[\side,inner sep=3.6pt,\shade] at
        ({\px+0.094*\tx},{\py+0.094*\ty}) {$t_{\i}$};
    \end{scope}
  }
\end{tikzpicture}%
}
\end{minipage}\hfill
\begin{minipage}[t]{0.505\linewidth}
\vspace{0pt}
\centering\footnotesize
\setlength{\tabcolsep}{1.7pt}
\begin{tabular*}{\linewidth}{@{\extracolsep{\fill}}cccc@{}}
\toprule
$i$ & $\tau$ & $p_i^\tau$ & $t_i$\\
\midrule
1 & $-$ & $(0.72390,0.27610)$ & $(1,-1)/\sqrt{2}$\\
  & $+$ & $(0.27610,0.72390)$ & \\
\addlinespace[0.8pt]
2 & $-$ & $(0.76822,0.46388)$ & $(0.99998,-0.00618)$\\
  & $+$ & $(0.23178,0.53612)$ & \\
\addlinespace[0.8pt]
3 & $-$ & $(0.53612,0.23178)$ & $(0.00618,-0.99998)$\\
  & $+$ & $(0.46388,0.76822)$ & \\
\bottomrule
\end{tabular*}
\end{minipage}
\caption{Directional superconvergence points for $P_2$ SIPG at
$\sigma_1$ and $\sigma_2$.}
\label{fig:p2-direction-points}
\end{figure}

At fixed $\sigma$, the equations \eqref{p2cha} involve only three unknown variables: the two coordinates of the sampling point and the direction angle, which means we need to solve an overdetermined system. In fact, there is no solution at $\sigma=8$.
We therefore include the penalty parameter $\sigma$ among
the unknowns.
Solving the equations \eqref{p2cha} for $p$, $t$, and $\sigma$, we find one
point--direction pair on each triangle at $\sigma_1\approx7.32029$
and two at $\sigma_2\approx10.25224$. Figure~\ref{fig:p2-direction-points}
gives the reference coordinates and unit directions of these pairs.

\subsection{Analysis of directional derivative superconvergence}\label{sec:theory}Subsection 4.1 identifies candidate
point--direction pairs through the local cubic
error profiles. This subsection will establish their
superconvergence for the global SIPG solution.
We first verify coercivity for
the penalty parameters and then
extend the Fourier analysis of the linear case
to quadratic elements.
\begin{lemma}\label{lem:p2-stability}
 The SIPG method is uniformly coercive for
$\sigma>4+\sqrt{10}$ on $V_{h,0}^2$.
\end{lemma}
\begin{proof}
	To control the interface terms in the SIPG bilinear form, we first establish a polynomial trace inequality on the reference triangles. On $T^-$, define the quadratic forms
	\[
	H(v)=\|\nabla v\|_{L^2(T^-)}^2,\qquad
	E(v)=\sum_{e\subset\partial T^-}|e|\,\|\nabla v\cdot n_e\|_{L^2(e)}^2.
	\]
	We seek the smallest constant $C$ such that $E(v)\le CH(v)$ for all $v\in P_2(T^-)$. Since both quadratic forms vanish on constant functions, we work on $P_2(T^-)/\mathbb R$ with the basis
	$(\chi_1,\ldots,\chi_5)=(\xi,\eta,\xi^2,\xi\eta,\eta^2).$ The corresponding matrices for quadratic forms have entries
\[
 \mathbf H_{ij}=\int_{T^-}\grad\chi_i\cdot\grad\chi_j\,dp,
 \qquad
 \mathbf E_{ij}=\sum_{e\subset\partial T^-}|e|
     \int_e \partial_{n_e}\chi_i\,\partial_{n_e}\chi_j\,ds.
\]
Writing $v=\sum_i c_i\chi_i$ and using the positive definiteness of
$\mathbf H$ on this basis, we obtain
$
 C=\max_{c\ne0}\frac{c^T\mathbf E c}{c^T\mathbf H c}.
$
Thus $C$ is the largest generalized eigenvalue of
$\mathbf E c=\lambda\mathbf H c$. Evaluating the triangle and edge
integrals gives
\[
 \det(\mathbf E-\lambda\mathbf H)
 =-\frac{1}{7776}(\lambda-6)
   (\lambda^2-16\lambda+24)(\lambda^2-12\lambda+12).
\]
The largest eigenvalue is $8+2\sqrt{10}$, so $E(v)\le(8+2\sqrt{10})H(v)$.
Reflection gives the same bound on $T^+$. Scaling to each element and averaging
the two traces on each edge gives
\[
 \sum_e |e|\,\|\{\grad v_h\}\cdot n_e\|_{L^2(e)}^2
 \le (4+\sqrt{10})\sum_K\|\grad v_h\|_{L^2(K)}^2.
\]
Applying the Cauchy--Schwarz inequality to \eqref{eq:bilinear} yields
\[
 \thinmuskip=2mu \medmuskip=2mu \thickmuskip=3mu
 a_h(v_h,v_h)\ge
 \left(1-\sqrt{(4+\sqrt{10})/\sigma}\right)
 \left(\sum_K\|\grad v_h\|_{L^2(K)}^2+
       \sigma\sum_e |e|^{-1}\|[v_h]\|_{L^2(e)}^2\right).
\]
Since $\sigma>4+\sqrt{10}$, this establishes uniform coercivity in the DG norm.
\end{proof}

For a mean-zero $u\in H^6_{\rm per}(\Omega)$, let $u_h$ be its $P_2$
SIPG approximation with $f=-\Delta u$. For $p\in\overline{T^\tau}$ and
$|t|=1$, write $c_j^\tau(p,t)=t\cdot\grad_p\psi_j^\tau(p)$. Using a Fourier analysis analogous to that in Theorem~\ref{thm:analysis-gradient-expansion}, we obtain the following uniform directional derivative error expansion.

\begin{theorem}\label{thm:expansion}
For each fixed uniformly coercive penalty, the elementwise directional
derivative error satisfies
\begin{align}
 &t\cdot\nabla(u-u_h)|_{K_{\ell,\tau}}\bigl(h(\ell+p)\bigr)\notag\\
 &\quad=h^2\left(\tfrac16 u_{xxx}c_1^\tau+\tfrac12 u_{xxy}c_2^\tau
       +\tfrac12 u_{xyy}c_3^\tau+\tfrac16 u_{yyy}c_4^\tau\right)
       +\mathcal R_{h,\ell,\tau}(p,t),\label{eq:global-expansion}
    \end{align}
    where the remainder has the following bound
    \begin{align}
\max_{\ell,\tau}\sup_{p\in\overline{T^\tau},\,|t|=1}
       |\mathcal R_{h,\ell,\tau}(p,t)|
       \le C_\sigma h^3\|u\|_{H^6(\Omega)}.\label{eq:uniform-rem}
\end{align}
Here the derivatives of $u$ are evaluated at $h\ell$ and the coefficients
$c_j^\tau$ at $(p,t)$.
\end{theorem}
\begin{proof}
We follow the Fourier argument of Theorem~\ref{thm:analysis-gradient-expansion}.
With quadratic nodal interpolation, the energy and duality estimates in
Section~\ref{sec:analysis} give
\[
 \|u-u_h\|_*+h^{-1}\|u-u_h\|_{L^2(\Omega)}
 \le C_\sigma h^2 |u|_{H^3(\Omega)}.
\]
For the Fourier mode $e^{i\kappa\cdot x}$, set $\theta=h\kappa$ and
$\delta=U(\theta)-E(\theta)$, where $U(\theta),E(\theta)\in\mathbb C^{12}$
are the nodal coefficient vectors of the $P_2$ SIPG solution and the
quadratic nodal interpolant of the Fourier mode, respectively.
Let $A(\theta)\in\mathbb C^{12\times12}$ denote the corresponding
Fourier cell matrix, with $A_0=A(0)$.
The $L^2$ estimate and the reference mass matrix give
$\|\delta\|\le C_\sigma|\theta|^3$ for every $\kappa$.

For $|\theta|\le1$, $I_2$ reproduces the Taylor terms through degree two.
The cubic term $-i(\theta\cdot p)^3/6$ has correction vector
\[
 Z_\theta=-\tfrac i6
  \left(\theta_1^3Z_1+3\theta_1^2\theta_2Z_2+
        3\theta_1\theta_2^2Z_3+\theta_2^3Z_4\right),
\]
where $Z_j$ is column $j$ of $Z$. Its interpolation error is periodic,
and the Taylor remainder is $O(|\theta|^4)$ in the piecewise
$W^{1,\infty}$ norm on the fixed neighboring cells. Applying the same
cell residual identity as in Section~\ref{sec:analysis} gives
\[
 A(\theta)\delta=A_0 Z_\theta+O_\sigma(|\theta|^4),\qquad
 \|A(\theta)-A_0\|\le C_\sigma|\theta|.
\]
Hence $A_0(\delta-Z_\theta)=O_\sigma(|\theta|^4)$. By coercivity,
$A_0$ is invertible on the orthogonal complement of the constant vector.
Since differentiation annihilates the constant component, the error in
the reference gradient after subtracting the cubic profiles is
$O_\sigma(|\theta|^4)$. Multiplication by $h^{-1}e^{i\theta\cdot\ell}$
gives \eqref{eq:global-expansion} for this mode with remainder bounded
by $C_\sigma h^3|\kappa|^4$.

For $|\theta|>1$, the coefficient estimate gives
$\|U(\theta)\|\le C_\sigma(1+|\theta|^3)$. The exact derivative,
the discrete derivative and the cubic leading term are then bounded by
$C_\sigma h^{-1}|\theta|^4$. Summing the single-mode remainders as in
Section~\ref{sec:analysis} proves \eqref{eq:uniform-rem}, since
$\sum_{\kappa\ne0}|\kappa|^4|\widehat u_\kappa|\le C\|u\|_{H^6(\Omega)}$.
\end{proof}

At the pairs constructed in Section~\ref{sec:p2-construction}, the four
coefficients $c_j^\tau(p^\tau,t)$ vanish, so the superconvergence of the directional derivative follows directly
from Theorem~\ref{thm:expansion}.

\begin{theorem}\label{cor:third}
Under the assumptions of Theorem~4.2, for each pair $(p^\tau,t)$ shown in Figure~\ref{fig:p2-direction-points}
and its corresponding penalty $\sigma$, $p^\tau$ is a superconvergence
point for the directional derivative $t\cdot\nabla u_h$ of the $P_2$ SIPG solution, with
\[
 \max_{\ell,\tau}\bigl|t\cdot\nabla(u-u_h)|_{K_{\ell,\tau}}
       \bigl(h(\ell+p^\tau)\bigr)\bigr|
 \le C_\sigma h^3\|u\|_{H^6(\Omega)}.
\]
\end{theorem}

\section{Numerical experiments}\label{sec:numerics}
We first test the superconvergence of directional derivatives for the periodic $P_1$ and $P_2$ SIPG approximations. For conforming finite elements, Babu\v{s}ka et al.~\cite{BabuskaEtAl1994Interior} showed that periodic cell problems can characterize the leading error behavior in the interior of nonperiodic boundary-value problems. Motivated by this observation, we examine the convergence rates of SIPG point--direction pairs under homogeneous Dirichlet and Neumann boundary conditions. Furthermore, we consider a more general elliptic problem with variable diffusion and reaction coefficients.

\subsection{Periodic boundary conditions}
\begin{samepage}
For both the $P_1$ and $P_2$ elements, we solve the periodic Poisson
problem \eqref{eq:problem} on $\Omega=(0,1)^2$ with right-hand side
\begin{equation*}
 \begin{aligned}
 f(x,y)=(2\pi)^2\bigl[&5\cos(2\pi(x+2y))+2\sin(2\pi(2x-y))\\
                      &{}+0.3\cos(2\pi x)+0.2\sin(2\pi y)\bigr].
 \end{aligned}
\end{equation*}
The corresponding exact solution is
\begin{equation*}
 u(x,y)=\cos(2\pi(x+2y))+0.4\sin(2\pi(2x-y))
       +0.3\cos(2\pi x)+0.2\sin(2\pi y).
\end{equation*}
\end{samepage}
For each mesh size $h=1/N$ and each slope $m_i$, $i=1,2,3$, we evaluate
the directional derivative along $t_i$ at the corresponding reference point
$p_i^\tau$ on each triangle. The maximum error over the mesh and
the convergence rate are computed by
\begin{equation*}
 E_{N,i}=\max_{\ell,\tau}
 \left|t_i\cdot\nabla(u-u_h)|_{K_{\ell,\tau}}\bigl(h(\ell+p_i^\tau)\bigr)\right|,
 \qquad r_{N,i}=\log_2\!\left(\frac{E_{N/2,i}}{E_{N,i}}\right).
\end{equation*}
\begin{table}[!htb]
	\centering
	\caption{Directional derivative errors and convergence rates for $P_1$ at $\sigma=8$ under periodic boundary conditions.}\label{tab:numerical-direction-errors}
	\small\setlength{\tabcolsep}{4pt}
	\begin{tabular*}{\linewidth}{@{\extracolsep{\fill}}r rr rr rr@{}}\toprule
		\multicolumn{1}{@{}c}{\multirow{2}{*}[-0.22em]{$N$}} & \multicolumn{2}{c}{$m_1$} & \multicolumn{2}{c}{$m_2$} & \multicolumn{2}{c}{$m_3$}\\
		\cmidrule(lr){2-3}\cmidrule(lr){4-5}\cmidrule(lr){6-7}
		& Error & Rate & Error & Rate & Error & Rate\\\midrule
		8 & $2.1276\times10^{0}$ & $*$ & $3.8072\times10^{0}$ & $*$ & $3.6410\times10^{0}$ & $*$\\
		16 & $6.5110\times10^{-1}$ & $1.7083$ & $1.2561\times10^{0}$ & $1.5998$ & $1.1318\times10^{0}$ & $1.6858$\\
		32 & $1.7457\times10^{-1}$ & $1.8990$ & $3.3953\times10^{-1}$ & $1.8873$ & $3.0636\times10^{-1}$ & $1.8852$\\
		64 & $4.4439\times10^{-2}$ & $1.9739$ & $8.6705\times10^{-2}$ & $1.9693$ & $7.8200\times10^{-2}$ & $1.9700$\\
		128 & $1.1161\times10^{-2}$ & $1.9934$ & $2.1794\times10^{-2}$ & $1.9922$ & $1.9668\times10^{-2}$ & $1.9913$\\\bottomrule
	\end{tabular*}
\end{table}

\begin{table}[!htb]
	\centering
	\caption{Directional derivative errors and convergence rates for the three $P_2$ pairs in Figure~\ref{fig:p2-direction-points} under periodic boundary conditions.}\label{tab:p2-direction-errors}
	\small\setlength{\tabcolsep}{4pt}
	\begin{tabular*}{\linewidth}{@{\extracolsep{\fill}}r rr rr rr@{}}\toprule
		\multicolumn{1}{@{}c}{\multirow{2}{*}[-0.22em]{$N$}} & \multicolumn{2}{c}{$m_1$ ($\sigma_1$)} & \multicolumn{2}{c}{$m_2$ ($\sigma_2$)} & \multicolumn{2}{c}{$m_3$ ($\sigma_2$)}\\
		\cmidrule(lr){2-3}\cmidrule(lr){4-5}\cmidrule(lr){6-7}
		& Error & Rate & Error & Rate & Error & Rate\\\midrule
		8 & $3.2023\times10^{-1}$ & $*$ & $1.7861\times10^{-1}$ & $*$ & $2.9397\times10^{-1}$ & $*$\\
		16 & $5.1922\times10^{-2}$ & $2.6247$ & $2.0847\times10^{-2}$ & $3.0989$ & $2.8247\times10^{-2}$ & $3.3795$\\
		32 & $6.7934\times10^{-3}$ & $2.9341$ & $2.6164\times10^{-3}$ & $2.9941$ & $3.3220\times10^{-3}$ & $3.0879$\\
		64 & $8.6227\times10^{-4}$ & $2.9779$ & $3.2760\times10^{-4}$ & $2.9976$ & $4.1002\times10^{-4}$ & $3.0183$\\
		128 & $1.0807\times10^{-4}$ & $2.9962$ & $4.0969\times10^{-5}$ & $2.9993$ & $5.1094\times10^{-5}$ & $3.0045$\\\bottomrule
	\end{tabular*}
\end{table}

For $P_1$ elements, we set $\sigma=8$.
Table~\ref{tab:numerical-direction-errors} gives the error and convergence rate for
each slope in \eqref{eq:slopes} at the points in \eqref{eq:points}.
All three rates approach two, as predicted by Theorem~\ref{thm:directional}.

For the $P_2$ element, we use the pairs in Figure~\ref{fig:p2-direction-points},
with
$m_1=-1$ at $\sigma_1$ and the two slopes $m_2\approx-0.006185$
and $m_3\approx-161.691$ at $\sigma_2$.
For each penalty we compute the corresponding SIPG solution.
The convergence rates in Table~\ref{tab:p2-direction-errors} approach three,
as predicted by Theorem~\ref{cor:third}.
\subsection{Dirichlet and Neumann boundary conditions}\label{sec:numerics-boundary}
For Dirichlet and Neumann boundary conditions, we still use the same triangulation, penalties, and point--direction
pairs as the periodic experiment. Homogeneous Dirichlet conditions are imposed weakly through the standard SIPG boundary terms, whereas homogeneous Neumann conditions are treated naturally, without additional boundary flux or penalty terms; see~\cite{MullerSchotzauSchwab2017}. The solution  is computed on the entire unit square and the maximum directional derivative error is taken over all sampling points $h(\ell+p_i^\tau)$ in the fixed subdomain $\Omega_{\mathrm{int}}=[1/8,7/8]^2$.

For the homogeneous Dirichlet problem, we take the right side $f_D=5\pi^2u_D$ with the exact solution
\[
 u_D(x,y)=\sin(\pi x)\sin(2\pi y)+0.3\sin(2\pi x)\sin(\pi y),
\]
which vanishes on $\partial\Omega$.
 Tables~\ref{tab:dirichlet-p1} and~\ref{tab:dirichlet-p2}
give the interior errors for the linear and quadratic elements, respectively.

\begin{table}[!htb]
\centering
\caption{Directional derivative errors and convergence rates for $P_1$ at $\sigma=8$ in $\Omega_{\mathrm{int}}$ under homogeneous Dirichlet boundary conditions.}\label{tab:dirichlet-p1}
\small\setlength{\tabcolsep}{4pt}
\begin{tabular*}{\linewidth}{@{\extracolsep{\fill}}r rr rr rr@{}}\toprule
\multicolumn{1}{@{}c}{\multirow{2}{*}[-0.22em]{$N$}} & \multicolumn{2}{c}{$m_1$} & \multicolumn{2}{c}{$m_2$} & \multicolumn{2}{c}{$m_3$}\\
\cmidrule(lr){2-3}\cmidrule(lr){4-5}\cmidrule(lr){6-7}
 & Error & Rate & Error & Rate & Error & Rate\\\midrule
8 & $2.1331\times10^{-1}$ & $*$ & $3.9562\times10^{-1}$ & $*$ & $3.4619\times10^{-1}$ & $*$\\
16 & $6.1810\times10^{-2}$ & $1.7870$ & $1.0914\times10^{-1}$ & $1.8579$ & $9.7190\times10^{-2}$ & $1.8327$\\
32 & $1.6306\times10^{-2}$ & $1.9224$ & $2.8058\times10^{-2}$ & $1.9597$ & $2.5102\times10^{-2}$ & $1.9530$\\
64 & $4.1344\times10^{-3}$ & $1.9797$ & $7.0731\times10^{-3}$ & $1.9880$ & $6.3369\times10^{-3}$ & $1.9860$\\
128 & $1.0392\times10^{-3}$ & $1.9922$ & $1.7731\times10^{-3}$ & $1.9961$ & $1.5893\times10^{-3}$ & $1.9954$\\\bottomrule
\end{tabular*}
\end{table}

\begin{table}[!htb]
\centering
\caption{ Directional derivative errors and convergence rates for the three $P_2$ pairs in Figure~\ref{fig:p2-direction-points} in $\Omega_{\mathrm{int}}$ under homogeneous Dirichlet boundary conditions.}\label{tab:dirichlet-p2}
\small\setlength{\tabcolsep}{4pt}
\begin{tabular*}{\linewidth}{@{\extracolsep{\fill}}r rr rr rr@{}}\toprule
\multicolumn{1}{@{}c}{\multirow{2}{*}[-0.22em]{$N$}} & \multicolumn{2}{c}{$m_1$ ($\sigma_1$)} & \multicolumn{2}{c}{$m_2$ ($\sigma_2$)} & \multicolumn{2}{c}{$m_3$ ($\sigma_2$)}\\
\cmidrule(lr){2-3}\cmidrule(lr){4-5}\cmidrule(lr){6-7}
 & Error & Rate & Error & Rate & Error & Rate\\\midrule
8 & $1.8668\times10^{-2}$ & $*$ & $9.1115\times10^{-3}$ & $*$ & $1.0531\times10^{-2}$ & $*$\\
16 & $2.3449\times10^{-3}$ & $2.9929$ & $7.9682\times10^{-4}$ & $3.5154$ & $9.5370\times10^{-4}$ & $3.4650$\\
32 & $2.9690\times10^{-4}$ & $2.9815$ & $9.2982\times10^{-5}$ & $3.0992$ & $1.1250\times10^{-4}$ & $3.0836$\\
64 & $3.7248\times10^{-5}$ & $2.9947$ & $1.1219\times10^{-5}$ & $3.0510$ & $1.3903\times10^{-5}$ & $3.0165$\\
128 & $4.6575\times10^{-6}$ & $2.9995$ & $1.3785\times10^{-6}$ & $3.0248$ & $1.7298\times10^{-6}$ & $3.0067$\\\bottomrule
\end{tabular*}
\end{table}
For the homogeneous Neumann problem, we take $f_N=5\pi^2u_N$ with
\[
u_N(x,y)=\cos(\pi x)\cos(2\pi y)+0.3\cos(2\pi x)\cos(\pi y).
\]
This solution satisfies $\partial_n u_N=0$ on $\partial\Omega$ and has zero
mean value. The SIPG stiffness matrix has kernel $\operatorname{span}\{\mathbf{1}\}$ and rank $n-1$, where $n=6N^2$ for $P_1$ and $n=12N^2$ for $P_2$. Under the compatibility condition $(f,1)=0$, we fix the first coefficient at zero and solve the reduced system by deleting the corresponding row and column. Let $\widetilde u_h$ denote the resulting finite element function. The unique mean-zero solution is $u_h=\widetilde u_h-|\Omega|^{-1}\int_\Omega\widetilde u_h\,dx$.
Tables~\ref{tab:neumann-p1}
and~\ref{tab:neumann-p2} report the errors at the same interior points.
\begin{table}[!htb]
	\centering
	\caption{Directional derivative errors and convergence rates for $P_1$ at $\sigma=8$ in $\Omega_{\mathrm{int}}$ under homogeneous Neumann boundary conditions.}\label{tab:neumann-p1}
	\small\setlength{\tabcolsep}{4pt}
	\begin{tabular*}{\linewidth}{@{\extracolsep{\fill}}r rr rr rr@{}}\toprule
		\multicolumn{1}{@{}c}{\multirow{2}{*}[-0.22em]{$N$}} & \multicolumn{2}{c}{$m_1$} & \multicolumn{2}{c}{$m_2$} & \multicolumn{2}{c}{$m_3$}\\
		\cmidrule(lr){2-3}\cmidrule(lr){4-5}\cmidrule(lr){6-7}
		& Error & Rate & Error & Rate & Error & Rate\\\midrule
		8 & $2.1662\times10^{-1}$ & $*$ & $3.8676\times10^{-1}$ & $*$ & $3.2444\times10^{-1}$ & $*$\\
		16 & $5.8839\times10^{-2}$ & $1.8803$ & $1.0891\times10^{-1}$ & $1.8283$ & $9.1553\times10^{-2}$ & $1.8253$\\
		32 & $1.5040\times10^{-2}$ & $1.9679$ & $2.8450\times10^{-2}$ & $1.9366$ & $2.3601\times10^{-2}$ & $1.9558$\\
		64 & $3.7827\times10^{-3}$ & $1.9913$ & $7.2365\times10^{-3}$ & $1.9751$ & $5.9638\times10^{-3}$ & $1.9845$\\
		128 & $9.4729\times10^{-4}$ & $1.9975$ & $1.8226\times10^{-3}$ & $1.9893$ & $1.4967\times10^{-3}$ & $1.9945$\\\bottomrule
	\end{tabular*}
\end{table}

\begin{table}[!htb]
\centering
\caption{Directional derivative errors and convergence rates for the three $P_2$ pairs in Figure~\ref{fig:p2-direction-points} in $\Omega_{\mathrm{int}}$ under homogeneous Neumann boundary conditions.}\label{tab:neumann-p2}
\small\setlength{\tabcolsep}{4pt}
\begin{tabular*}{\linewidth}{@{\extracolsep{\fill}}r rr rr rr@{}}\toprule
\multicolumn{1}{@{}c}{\multirow{2}{*}[-0.22em]{$N$}} & \multicolumn{2}{c}{$m_1$ ($\sigma_1$)} & \multicolumn{2}{c}{$m_2$ ($\sigma_2$)} & \multicolumn{2}{c}{$m_3$ ($\sigma_2$)}\\
\cmidrule(lr){2-3}\cmidrule(lr){4-5}\cmidrule(lr){6-7}
 & Error & Rate & Error & Rate & Error & Rate\\\midrule
8 & $1.4871\times10^{-2}$ & $*$ & $6.1044\times10^{-3}$ & $*$ & $9.1603\times10^{-3}$ & $*$\\
16 & $2.1213\times10^{-3}$ & $2.8095$ & $8.1594\times10^{-4}$ & $2.9033$ & $9.4724\times10^{-4}$ & $3.2736$\\
32 & $2.6198\times10^{-4}$ & $3.0174$ & $9.9417\times10^{-5}$ & $3.0369$ & $1.0962\times10^{-4}$ & $3.1112$\\
64 & $3.2758\times10^{-5}$ & $2.9995$ & $1.2317\times10^{-5}$ & $3.0128$ & $1.3146\times10^{-5}$ & $3.0598$\\
128 & $4.0930\times10^{-6}$ & $3.0006$ & $1.5335\times10^{-6}$ & $3.0058$ & $1.6106\times10^{-6}$ & $3.0290$\\\bottomrule
\end{tabular*}
\end{table}

Under both boundary conditions, all three interior rates approach two for
$P_1$ and three for $P_2$. This
 is consistent with the findings of Babu\v{s}ka et al.~\cite{BabuskaEtAl1994Interior} that superconvergence points identified through periodic cell problems can retain their enhanced accuracy in the interior of nonperiodic boundary-value problems.

We also take the maximum over the sampling points in
$\Omega_{2h}=[2h,1-2h]^2$ for each boundary condition. The Element columns in the tables below indicate where
the maximum directional derivative errors are attained,
with $(i,j)$ denoting the cell index and $\pm$
identifying the corresponding reference triangles $T^\pm$.

Tables~\ref{tab:dirichlet-two-p1} and~\ref{tab:dirichlet-two-p2} give the
Dirichlet results on $\Omega_{2h}$. For $P_1$ elements, approximately second-order convergence
is observed, whereas for $P_2$ elements, the third-order
convergence is not maintained as $N$ increases.
In both cases, the maximum directional derivative errors
are mostly attained in elements along the boundary
of the sampling region, but not necessarily near its corners.

\begin{table}[!htb]
\centering
\caption{Directional derivative errors and convergence rates in $\Omega_{2h}$ for the homogeneous Dirichlet problem with $P_1$ elements at $\sigma=8$.}\label{tab:dirichlet-two-p1}
\footnotesize\setlength{\tabcolsep}{2pt}
\begin{tabular*}{\linewidth}{@{\extracolsep{\fill}}r rrc rrc rrc@{}}\toprule
\multicolumn{1}{@{}c}{\multirow{2}{*}[-0.22em]{$N$}} & \multicolumn{3}{c}{$m_1$} & \multicolumn{3}{c}{$m_2$} & \multicolumn{3}{c}{$m_3$}\\
\cmidrule(lr){2-4}\cmidrule(lr){5-7}\cmidrule(lr){8-10}
 & Error & Rate & Element & Error & Rate & Element & Error & Rate & Element\\\midrule
8 & $1.63\mathord{\times}10^{-1}$ & $*$ & $(3,\!4)^{+}$ & $3.96\mathord{\times}10^{-1}$ & $*$ & $(4,\!3)^{+}$ & $3.46\mathord{\times}10^{-1}$ & $*$ & $(4,\!3)^{+}$\\
16 & $6.18\mathord{\times}10^{-2}$ & $1.40$ & $(13,\!12)^{-}$ & $1.09\mathord{\times}10^{-1}$ & $1.86$ & $(7,\!8)^{-}$ & $9.72\mathord{\times}10^{-2}$ & $1.83$ & $(8,\!7)^{+}$\\
32 & $1.87\mathord{\times}10^{-2}$ & $1.73$ & $(29,\!22)^{-}$ & $2.81\mathord{\times}10^{-2}$ & $1.96$ & $(16,\!15)^{+}$ & $2.51\mathord{\times}10^{-2}$ & $1.95$ & $(15,\!16)^{-}$\\
64 & $4.93\mathord{\times}10^{-3}$ & $1.92$ & $(61,\!42)^{-}$ & $7.07\mathord{\times}10^{-3}$ & $1.99$ & $(32,\!31)^{+}$ & $6.44\mathord{\times}10^{-3}$ & $1.96$ & $(27,\!2)^{-}$\\
128 & $1.26\mathord{\times}10^{-3}$ & $1.97$ & $(2,\!44)^{+}$ & $1.77\mathord{\times}10^{-3}$ & $2.00$ & $(64,\!63)^{+}$ & $1.65\mathord{\times}10^{-3}$ & $1.97$ & $(58,\!2)^{-}$\\
256 & $3.20\mathord{\times}10^{-4}$ & $1.98$ & $(2,\!90)^{+}$ & $4.44\mathord{\times}10^{-4}$ & $2.00$ & $(128,\!127)^{+}$ & $4.15\mathord{\times}10^{-4}$ & $1.99$ & $(120,\!2)^{-}$\\
512 & $8.12\mathord{\times}10^{-5}$ & $1.98$ & $(2,\!184)^{+}$ & $1.11\mathord{\times}10^{-4}$ & $2.00$ & $(255,\!256)^{-}$ & $1.04\mathord{\times}10^{-4}$ & $1.99$ & $(245,\!2)^{-}$\\\bottomrule
\end{tabular*}
\end{table}

\begin{table}[!htb]
\centering
\caption{Directional derivative errors and convergence rates in $\Omega_{2h}$ for the homogeneous Dirichlet problem with $P_2$ elements.}\label{tab:dirichlet-two-p2}
\footnotesize\setlength{\tabcolsep}{2pt}
\begin{tabular*}{\linewidth}{@{\extracolsep{\fill}}r rrc rrc rrc@{}}\toprule
\multicolumn{1}{@{}c}{\multirow{2}{*}[-0.22em]{$N$}} & \multicolumn{3}{c}{$m_1$ ($\sigma_1$)} & \multicolumn{3}{c}{$m_2$ ($\sigma_2$)} & \multicolumn{3}{c}{$m_3$ ($\sigma_2$)}\\
\cmidrule(lr){2-4}\cmidrule(lr){5-7}\cmidrule(lr){8-10}
 & Error & Rate & Element & Error & Rate & Element & Error & Rate & Element\\\midrule
8 & $1.87\mathord{\times}10^{-2}$ & $*$ & $(5,\!5)^{+}$ & $7.07\mathord{\times}10^{-3}$ & $*$ & $(4,\!2)^{-}$ & $6.82\mathord{\times}10^{-3}$ & $*$ & $(2,\!5)^{+}$\\
16 & $2.34\mathord{\times}10^{-3}$ & $2.99$ & $(6,\!4)^{+}$ & $7.97\mathord{\times}10^{-4}$ & $3.15$ & $(11,\!3)^{-}$ & $9.54\mathord{\times}10^{-4}$ & $2.84$ & $(2,\!13)^{+}$\\
32 & $2.97\mathord{\times}10^{-4}$ & $2.98$ & $(12,\!8)^{+}$ & $9.30\mathord{\times}10^{-5}$ & $3.10$ & $(23,\!6)^{-}$ & $1.26\mathord{\times}10^{-4}$ & $2.92$ & $(3,\!29)^{+}$\\
64 & $3.72\mathord{\times}10^{-5}$ & $2.99$ & $(25,\!17)^{+}$ & $1.12\mathord{\times}10^{-5}$ & $3.05$ & $(48,\!12)^{-}$ & $1.65\mathord{\times}10^{-5}$ & $2.93$ & $(7,\!61)^{+}$\\
128 & $6.58\mathord{\times}10^{-6}$ & $2.50$ & $(71,\!2)^{-}$ & $1.38\mathord{\times}10^{-6}$ & $3.02$ & $(97,\!24)^{-}$ & $2.28\mathord{\times}10^{-6}$ & $2.85$ & $(20,\!125)^{+}$\\
256 & $1.47\mathord{\times}10^{-6}$ & $2.16$ & $(136,\!2)^{-}$ & $1.71\mathord{\times}10^{-7}$ & $3.01$ & $(194,\!49)^{-}$ & $3.76\mathord{\times}10^{-7}$ & $2.60$ & $(73,\!253)^{+}$\\
512 & $3.51\mathord{\times}10^{-7}$ & $2.06$ & $(262,\!2)^{-}$ & $3.66\mathord{\times}10^{-8}$ & $2.22$ & $(2,\!130)^{+}$ & $8.35\mathord{\times}10^{-8}$ & $2.17$ & $(287,\!2)^{-}$\\\bottomrule
\end{tabular*}
\end{table}

Tables~\ref{tab:neumann-two-p1} and~\ref{tab:neumann-two-p2} give the
Neumann results on $\Omega_{2h}$. As shown in the tables, the convergence rates for $P_1$
elements decrease to first order, whereas, somewhat
surprisingly, those for $P_2$ elements remain close to
third order. In both cases, as $N$ increases, the maximum
directional derivative errors are mostly attained
in elements near the corners of the domain.

\begin{table}[!htb]
\centering
\caption{Directional derivative errors and convergence rates in $\Omega_{2h}$ for the Neumann problem with $P_1$ elements at $\sigma=8$.}\label{tab:neumann-two-p1}
\footnotesize\setlength{\tabcolsep}{2pt}
\begin{tabular*}{\linewidth}{@{\extracolsep{\fill}}r rrc rrc rrc@{}}\toprule
\multicolumn{1}{@{}c}{\multirow{2}{*}[-0.22em]{$N$}} & \multicolumn{3}{c}{$m_1$} & \multicolumn{3}{c}{$m_2$} & \multicolumn{3}{c}{$m_3$}\\
\cmidrule(lr){2-4}\cmidrule(lr){5-7}\cmidrule(lr){8-10}
 & Error & Rate & Element & Error & Rate & Element & Error & Rate & Element\\\midrule
8 & $2.17\mathord{\times}10^{-1}$ & $*$ & $(3,\!4)^{-}$ & $3.60\mathord{\times}10^{-1}$ & $*$ & $(3,\!4)^{-}$ & $2.66\mathord{\times}10^{-1}$ & $*$ & $(2,\!5)^{+}$\\
16 & $5.88\mathord{\times}10^{-2}$ & $1.88$ & $(8,\!7)^{+}$ & $1.09\mathord{\times}10^{-1}$ & $1.72$ & $(13,\!12)^{-}$ & $9.16\mathord{\times}10^{-2}$ & $1.54$ & $(13,\!11)^{-}$\\
32 & $1.67\mathord{\times}10^{-2}$ & $1.82$ & $(20,\!29)^{+}$ & $3.15\mathord{\times}10^{-2}$ & $1.79$ & $(29,\!23)^{-}$ & $2.59\mathord{\times}10^{-2}$ & $1.82$ & $(29,\!22)^{-}$\\
64 & $6.83\mathord{\times}10^{-3}$ & $1.29$ & $(61,\!61)^{+}$ & $8.65\mathord{\times}10^{-3}$ & $1.87$ & $(61,\!44)^{-}$ & $7.11\mathord{\times}10^{-3}$ & $1.87$ & $(61,\!61)^{-}$\\
128 & $4.19\mathord{\times}10^{-3}$ & $0.70$ & $(2,\!2)^{-}$ & $5.09\mathord{\times}10^{-3}$ & $0.77$ & $(2,\!2)^{+}$ & $4.31\mathord{\times}10^{-3}$ & $0.72$ & $(2,\!2)^{+}$\\
256 & $2.21\mathord{\times}10^{-3}$ & $0.93$ & $(2,\!2)^{-}$ & $2.70\mathord{\times}10^{-3}$ & $0.91$ & $(2,\!2)^{-}$ & $2.24\mathord{\times}10^{-3}$ & $0.94$ & $(2,\!2)^{+}$\\
512 & $1.12\mathord{\times}10^{-3}$ & $0.98$ & $(2,\!2)^{-}$ & $1.37\mathord{\times}10^{-3}$ & $0.98$ & $(2,\!2)^{-}$ & $1.13\mathord{\times}10^{-3}$ & $0.99$ & $(2,\!2)^{+}$\\\bottomrule
\end{tabular*}
\end{table}

\begin{table}[!htb]
\centering
\caption{Directional derivative errors and convergence rates in $\Omega_{2h}$ for the Neumann problem with $P_2$ elements.}\label{tab:neumann-two-p2}
\footnotesize\setlength{\tabcolsep}{2pt}
\begin{tabular*}{\linewidth}{@{\extracolsep{\fill}}r rrc rrc rrc@{}}\toprule
\multicolumn{1}{@{}c}{\multirow{2}{*}[-0.22em]{$N$}} & \multicolumn{3}{c}{$m_1$ ($\sigma_1$)} & \multicolumn{3}{c}{$m_2$ ($\sigma_2$)} & \multicolumn{3}{c}{$m_3$ ($\sigma_2$)}\\
\cmidrule(lr){2-4}\cmidrule(lr){5-7}\cmidrule(lr){8-10}
 & Error & Rate & Element & Error & Rate & Element & Error & Rate & Element\\\midrule
8 & $1.32\mathord{\times}10^{-2}$ & $*$ & $(2,\!3)^{+}$ & $4.47\mathord{\times}10^{-3}$ & $*$ & $(2,\!5)^{+}$ & $8.33\mathord{\times}10^{-3}$ & $*$ & $(2,\!5)^{+}$\\
16 & $2.12\mathord{\times}10^{-3}$ & $2.64$ & $(2,\!7)^{+}$ & $8.16\mathord{\times}10^{-4}$ & $2.45$ & $(2,\!13)^{+}$ & $9.47\mathord{\times}10^{-4}$ & $3.14$ & $(2,\!13)^{+}$\\
32 & $2.71\mathord{\times}10^{-4}$ & $2.97$ & $(2,\!15)^{+}$ & $1.10\mathord{\times}10^{-4}$ & $2.89$ & $(2,\!29)^{+}$ & $1.12\mathord{\times}10^{-4}$ & $3.09$ & $(2,\!28)^{+}$\\
64 & $3.90\mathord{\times}10^{-5}$ & $2.80$ & $(61,\!61)^{+}$ & $1.47\mathord{\times}10^{-5}$ & $2.91$ & $(61,\!2)^{+}$ & $1.35\mathord{\times}10^{-5}$ & $3.05$ & $(2,\!60)^{+}$\\
128 & $5.08\mathord{\times}10^{-6}$ & $2.94$ & $(3,\!2)^{-}$ & $1.90\mathord{\times}10^{-6}$ & $2.96$ & $(125,\!2)^{+}$ & $1.66\mathord{\times}10^{-6}$ & $3.02$ & $(2,\!124)^{+}$\\
256 & $6.44\mathord{\times}10^{-7}$ & $2.98$ & $(252,\!253)^{+}$ & $2.39\mathord{\times}10^{-7}$ & $2.99$ & $(252,\!2)^{+}$ & $2.06\mathord{\times}10^{-7}$ & $3.01$ & $(2,\!252)^{+}$\\
512 & $8.14\mathord{\times}10^{-8}$ & $2.98$ & $(508,\!503)^{-}$ & $3.55\mathord{\times}10^{-8}$ & $2.75$ & $(2,\!208)^{+}$ & $3.63\mathord{\times}10^{-8}$ & $2.50$ & $(186,\!2)^{-}$\\\bottomrule
\end{tabular*}
\end{table}

\FloatBarrier
\subsection{The Poisson problem with constant forcing}\label{sec:unit-load}
We consider the Poisson problem under
homogeneous Dirichlet boundary conditions\[
-\Delta u=1\quad\text{in }\Omega=(0,1)^2,\qquad
u=0\quad\text{on }\partial\Omega.
\]
Separation of variables gives the exact solution
\[
\begin{aligned}
u(x,y)={}&\frac{x(1-x)+y(1-y)}{4}-\frac{2}{\pi^3}\sum_{j=0}^{\infty}
  \frac{1}{(2j+1)^3(1+e^{-(2j+1)\pi})}\cdot\\
&\Bigl[
  \bigl(e^{-(2j+1)\pi y}+e^{-(2j+1)\pi(1-y)}\bigr)\sin\bigl((2j+1)\pi x\bigr)\\
&
 +\bigl(e^{-(2j+1)\pi x}+e^{-(2j+1)\pi(1-x)}\bigr)\sin\bigl((2j+1)\pi y\bigr)
 \Bigr].
\end{aligned}
\]
We use a truncation tolerance of $10^{-16}$ when evaluating the directional derivatives of the exact solution.

Tables~\ref{tab:unit-fixed-p1} and~\ref{tab:unit-fixed-p2}
report the maximum directional derivative errors on
$\Omega_{\mathrm{int}}$.
All three point--direction pairs exhibit approximately
second-order convergence for $P_1$ elements and third-order
convergence for $P_2$ elements.

\begin{table}[!htb]
\centering
\caption{Directional derivative errors and convergence rates in $\Omega_{\mathrm{int}}$ for the constant-load Dirichlet problem using $P_1$ elements at $\sigma=8$.}\label{tab:unit-fixed-p1}
\footnotesize\setlength{\tabcolsep}{2pt}
\begin{tabular*}{\linewidth}{@{\extracolsep{\fill}}r rrc rrc rrc@{}}\toprule
\multicolumn{1}{@{}c}{\multirow{2}{*}[-0.22em]{$N$}} & \multicolumn{3}{c}{$m_1$} & \multicolumn{3}{c}{$m_2$} & \multicolumn{3}{c}{$m_3$}\\
\cmidrule(lr){2-4}\cmidrule(lr){5-7}\cmidrule(lr){8-10}
 & Error & Rate & Element & Error & Rate & Element & Error & Rate & Element\\\midrule
8 & $2.53\mathord{\times}10^{-3}$ & $*$ & $(1,\!1)^{-}$ & $4.66\mathord{\times}10^{-3}$ & $*$ & $(1,\!1)^{-}$ & $2.53\mathord{\times}10^{-3}$ & $*$ & $(1,\!1)^{+}$\\
16 & $6.02\mathord{\times}10^{-4}$ & $2.07$ & $(2,\!2)^{-}$ & $1.27\mathord{\times}10^{-3}$ & $1.88$ & $(2,\!2)^{-}$ & $6.02\mathord{\times}10^{-4}$ & $2.07$ & $(2,\!2)^{+}$\\
32 & $1.38\mathord{\times}10^{-4}$ & $2.13$ & $(4,\!4)^{-}$ & $3.26\mathord{\times}10^{-4}$ & $1.96$ & $(4,\!4)^{-}$ & $1.38\mathord{\times}10^{-4}$ & $2.13$ & $(4,\!4)^{+}$\\
64 & $3.28\mathord{\times}10^{-5}$ & $2.07$ & $(8,\!8)^{-}$ & $8.27\mathord{\times}10^{-5}$ & $1.98$ & $(8,\!8)^{-}$ & $3.28\mathord{\times}10^{-5}$ & $2.07$ & $(8,\!8)^{+}$\\
128 & $8.02\mathord{\times}10^{-6}$ & $2.03$ & $(16,\!16)^{-}$ & $2.08\mathord{\times}10^{-5}$ & $1.99$ & $(16,\!16)^{-}$ & $8.02\mathord{\times}10^{-6}$ & $2.03$ & $(16,\!16)^{+}$\\
256 & $1.99\mathord{\times}10^{-6}$ & $2.01$ & $(32,\!41)^{-}$ & $5.22\mathord{\times}10^{-6}$ & $2.00$ & $(32,\!32)^{-}$ & $1.99\mathord{\times}10^{-6}$ & $2.01$ & $(41,\!32)^{+}$\\
512 & $4.99\mathord{\times}10^{-7}$ & $2.00$ & $(64,\!85)^{-}$ & $1.31\mathord{\times}10^{-6}$ & $2.00$ & $(64,\!64)^{-}$ & $4.99\mathord{\times}10^{-7}$ & $2.00$ & $(85,\!64)^{+}$\\\bottomrule
\end{tabular*}
\end{table}

\begin{table}[!htb]
\centering
\caption{Directional derivative errors and convergence rates in $\Omega_{\mathrm{int}}$ for the constant-load Dirichlet problem using $P_2$ elements.}\label{tab:unit-fixed-p2}
\footnotesize\setlength{\tabcolsep}{2pt}
\begin{tabular*}{\linewidth}{@{\extracolsep{\fill}}r rrc rrc rrc@{}}\toprule
\multicolumn{1}{@{}c}{\multirow{2}{*}[-0.22em]{$N$}} & \multicolumn{3}{c}{$m_1$ ($\sigma_1$)} & \multicolumn{3}{c}{$m_2$ ($\sigma_2$)} & \multicolumn{3}{c}{$m_3$ ($\sigma_2$)}\\
\cmidrule(lr){2-4}\cmidrule(lr){5-7}\cmidrule(lr){8-10}
 & Error & Rate & Element & Error & Rate & Element & Error & Rate & Element\\\midrule
8 & $2.33\mathord{\times}10^{-4}$ & $*$ & $(6,\!1)^{-}$ & $2.59\mathord{\times}10^{-4}$ & $*$ & $(6,\!6)^{-}$ & $2.59\mathord{\times}10^{-4}$ & $*$ & $(6,\!6)^{+}$\\
16 & $4.32\mathord{\times}10^{-5}$ & $2.43$ & $(2,\!13)^{+}$ & $4.18\mathord{\times}10^{-5}$ & $2.63$ & $(13,\!13)^{-}$ & $4.18\mathord{\times}10^{-5}$ & $2.63$ & $(13,\!13)^{+}$\\
32 & $4.44\mathord{\times}10^{-6}$ & $3.28$ & $(4,\!27)^{+}$ & $6.01\mathord{\times}10^{-6}$ & $2.80$ & $(27,\!4)^{+}$ & $6.01\mathord{\times}10^{-6}$ & $2.80$ & $(4,\!27)^{-}$\\
64 & $5.89\mathord{\times}10^{-7}$ & $2.91$ & $(8,\!55)^{+}$ & $8.19\mathord{\times}10^{-7}$ & $2.88$ & $(55,\!8)^{+}$ & $8.19\mathord{\times}10^{-7}$ & $2.88$ & $(8,\!55)^{-}$\\
128 & $7.56\mathord{\times}10^{-8}$ & $2.96$ & $(16,\!111)^{+}$ & $1.07\mathord{\times}10^{-7}$ & $2.94$ & $(111,\!16)^{+}$ & $1.07\mathord{\times}10^{-7}$ & $2.94$ & $(16,\!111)^{-}$\\
256 & $9.62\mathord{\times}10^{-9}$ & $2.97$ & $(32,\!223)^{+}$ & $1.36\mathord{\times}10^{-8}$ & $2.97$ & $(223,\!32)^{+}$ & $1.36\mathord{\times}10^{-8}$ & $2.97$ & $(32,\!223)^{-}$\\
512 & $1.21\mathord{\times}10^{-9}$ & $2.99$ & $(64,\!447)^{+}$ & $1.72\mathord{\times}10^{-9}$ & $2.99$ & $(447,\!64)^{+}$ & $1.72\mathord{\times}10^{-9}$ & $2.99$ & $(64,\!447)^{-}$\\\bottomrule
\end{tabular*}
\end{table}

Tables~\ref{tab:unit-two-p1} and~\ref{tab:unit-two-p2} give the errors on
$\Omega_{2h}$. As shown in the tables, the convergence rates for both
$P_1$ and $P_2$ elements deteriorate to first order.
Moreover, all maximum directional derivative errors
are attained in elements near the corners of the domain.

\begin{table}[!htb]
\centering
\caption{Directional derivative errors and convergence rates in $\Omega_{2h}$ for the constant-load Dirichlet problem using $P_1$ elements at $\sigma=8$.}\label{tab:unit-two-p1}
\footnotesize\setlength{\tabcolsep}{2pt}
\begin{tabular*}{\linewidth}{@{\extracolsep{\fill}}r rrc rrc rrc@{}}\toprule
\multicolumn{1}{@{}c}{\multirow{2}{*}[-0.22em]{$N$}} & \multicolumn{3}{c}{$m_1$} & \multicolumn{3}{c}{$m_2$} & \multicolumn{3}{c}{$m_3$}\\
\cmidrule(lr){2-4}\cmidrule(lr){5-7}\cmidrule(lr){8-10}
 & Error & Rate & Element & Error & Rate & Element & Error & Rate & Element\\\midrule
8 & $1.28\mathord{\times}10^{-3}$ & $*$ & $(2,\!2)^{-}$ & $2.39\mathord{\times}10^{-3}$ & $*$ & $(5,\!5)^{-}$ & $1.28\mathord{\times}10^{-3}$ & $*$ & $(2,\!2)^{+}$\\
16 & $6.02\mathord{\times}10^{-4}$ & $1.09$ & $(2,\!2)^{-}$ & $1.27\mathord{\times}10^{-3}$ & $0.92$ & $(2,\!2)^{-}$ & $6.02\mathord{\times}10^{-4}$ & $1.09$ & $(2,\!2)^{+}$\\
32 & $2.85\mathord{\times}10^{-4}$ & $1.08$ & $(2,\!2)^{-}$ & $6.10\mathord{\times}10^{-4}$ & $1.06$ & $(2,\!2)^{-}$ & $2.85\mathord{\times}10^{-4}$ & $1.08$ & $(2,\!2)^{+}$\\
64 & $1.41\mathord{\times}10^{-4}$ & $1.02$ & $(2,\!2)^{-}$ & $3.01\mathord{\times}10^{-4}$ & $1.02$ & $(2,\!2)^{-}$ & $1.41\mathord{\times}10^{-4}$ & $1.02$ & $(2,\!2)^{+}$\\
128 & $7.06\mathord{\times}10^{-5}$ & $0.99$ & $(2,\!2)^{-}$ & $1.51\mathord{\times}10^{-4}$ & $1.00$ & $(2,\!2)^{-}$ & $7.06\mathord{\times}10^{-5}$ & $0.99$ & $(2,\!2)^{+}$\\
256 & $3.56\mathord{\times}10^{-5}$ & $0.99$ & $(2,\!2)^{-}$ & $7.54\mathord{\times}10^{-5}$ & $1.00$ & $(2,\!2)^{+}$ & $3.56\mathord{\times}10^{-5}$ & $0.99$ & $(2,\!2)^{+}$\\
512 & $1.80\mathord{\times}10^{-5}$ & $0.99$ & $(2,\!2)^{-}$ & $3.78\mathord{\times}10^{-5}$ & $1.00$ & $(2,\!2)^{+}$ & $1.80\mathord{\times}10^{-5}$ & $0.99$ & $(2,\!2)^{+}$\\\bottomrule
\end{tabular*}
\end{table}

\begin{table}[!htb]
\centering
\caption{Directional derivative errors and convergence rates in $\Omega_{2h}$ for the constant-load Dirichlet problem using $P_2$ elements.}\label{tab:unit-two-p2}
\footnotesize\setlength{\tabcolsep}{2pt}
\begin{tabular*}{\linewidth}{@{\extracolsep{\fill}}r rrc rrc rrc@{}}\toprule
\multicolumn{1}{@{}c}{\multirow{2}{*}[-0.22em]{$N$}} & \multicolumn{3}{c}{$m_1$ ($\sigma_1$)} & \multicolumn{3}{c}{$m_2$ ($\sigma_2$)} & \multicolumn{3}{c}{$m_3$ ($\sigma_2$)}\\
\cmidrule(lr){2-4}\cmidrule(lr){5-7}\cmidrule(lr){8-10}
 & Error & Rate & Element & Error & Rate & Element & Error & Rate & Element\\\midrule
8 & $1.03\mathord{\times}10^{-4}$ & $*$ & $(2,\!5)^{+}$ & $1.17\mathord{\times}10^{-4}$ & $*$ & $(5,\!5)^{-}$ & $1.17\mathord{\times}10^{-4}$ & $*$ & $(5,\!5)^{+}$\\
16 & $4.32\mathord{\times}10^{-5}$ & $1.26$ & $(2,\!13)^{+}$ & $4.18\mathord{\times}10^{-5}$ & $1.48$ & $(13,\!13)^{-}$ & $4.18\mathord{\times}10^{-5}$ & $1.48$ & $(13,\!13)^{+}$\\
32 & $2.12\mathord{\times}10^{-5}$ & $1.03$ & $(2,\!29)^{+}$ & $2.04\mathord{\times}10^{-5}$ & $1.03$ & $(29,\!29)^{-}$ & $2.04\mathord{\times}10^{-5}$ & $1.03$ & $(29,\!29)^{+}$\\
64 & $1.06\mathord{\times}10^{-5}$ & $1.00$ & $(2,\!61)^{+}$ & $1.02\mathord{\times}10^{-5}$ & $1.00$ & $(61,\!61)^{-}$ & $1.02\mathord{\times}10^{-5}$ & $1.00$ & $(61,\!61)^{+}$\\
128 & $5.28\mathord{\times}10^{-6}$ & $1.00$ & $(2,\!125)^{+}$ & $5.10\mathord{\times}10^{-6}$ & $1.00$ & $(125,\!125)^{-}$ & $5.10\mathord{\times}10^{-6}$ & $1.00$ & $(125,\!125)^{+}$\\
256 & $2.64\mathord{\times}10^{-6}$ & $1.00$ & $(2,\!253)^{+}$ & $2.55\mathord{\times}10^{-6}$ & $1.00$ & $(253,\!253)^{-}$ & $2.55\mathord{\times}10^{-6}$ & $1.00$ & $(253,\!253)^{+}$\\
512 & $1.32\mathord{\times}10^{-6}$ & $1.00$ & $(2,\!509)^{+}$ & $1.27\mathord{\times}10^{-6}$ & $1.00$ & $(509,\!509)^{-}$ & $1.27\mathord{\times}10^{-6}$ & $1.00$ & $(509,\!509)^{+}$\\\bottomrule
\end{tabular*}
\end{table}

\FloatBarrier
\subsection{A variable-coefficient diffusion--reaction problem}
We consider the variable-coefficient diffusion--reaction equation under homogeneous Dirichlet boundary conditions
\[
 -\nabla\cdot(a\nabla u)+bu=f \quad\text{in }\Omega,\qquad
 u=0 \quad\text{on }\partial\Omega,
\]
where $a(x,y)=1+x+y$ and $b(x,y)=1+x$. We use the same exact solution
$u_D$ as in subsection~\ref{sec:numerics-boundary} and set
$
 f=(5\pi^2a+b)u_D-\partial_x u_D-\partial_y u_D.
$ In this case,
the SIPG bilinear form
in \eqref{eq:bilinear} becomes
\begin{align*}
	a_h(w,v)
	={}&\sum_{K\in\mathcal T_h}\int_K a\nabla w\cdot\nabla v\,dx
	+(bw,v)\\
	&-\sum_{e\in\mathcal E_h}\int_e
	\bigl(\{a\nabla w\}\cdot n_e[v]
	+\{a\nabla v\}\cdot n_e[w]\bigr)\,ds\\
	&+\sum_{e\in\mathcal E_h}\int_e
	\frac{\sigma a}{|e|}[w][v]\,ds.
\end{align*}
On each boundary edge, we take $n_e$ to be the outward unit normal
and set $[v]=v$ and $\{a\nabla v\}=a\nabla v$.

Tables~\ref{tab:variable-p1} and~\ref{tab:variable-p2} give the maximum
directional derivative errors in $\Omega_{\mathrm{int}}$ at the point--direction pairs
identified for the Poisson problem. For all three pairs, the observed rates
approach two for $P_1$ and three for $P_2$.

\begin{table}[!htb]
\centering
\caption{Directional derivative errors and convergence rates in $\Omega_{\mathrm{int}}$ for the variable-coefficient problem with $P_1$ elements at $\sigma=8$.}\label{tab:variable-p1}
\small\setlength{\tabcolsep}{4pt}
\begin{tabular*}{\linewidth}{@{\extracolsep{\fill}}r rr rr rr@{}}\toprule
\multicolumn{1}{@{}c}{\multirow{2}{*}[-0.22em]{$N$}} & \multicolumn{2}{c}{$m_1$} & \multicolumn{2}{c}{$m_2$} & \multicolumn{2}{c}{$m_3$}\\
\cmidrule(lr){2-3}\cmidrule(lr){4-5}\cmidrule(lr){6-7}
 & Error & Rate & Error & Rate & Error & Rate\\\midrule
8 & $2.2359\times10^{-1}$ & $*$ & $3.9849\times10^{-1}$ & $*$ & $3.5880\times10^{-1}$ & $*$\\
16 & $6.5485\times10^{-2}$ & $1.7716$ & $1.0922\times10^{-1}$ & $1.8672$ & $9.8455\times10^{-2}$ & $1.8656$\\
32 & $1.6900\times10^{-2}$ & $1.9542$ & $2.8159\times10^{-2}$ & $1.9556$ & $2.5173\times10^{-2}$ & $1.9676$\\
64 & $4.2623\times10^{-3}$ & $1.9873$ & $7.0864\times10^{-3}$ & $1.9905$ & $6.3389\times10^{-3}$ & $1.9896$\\
128 & $1.0684\times10^{-3}$ & $1.9962$ & $1.7763\times10^{-3}$ & $1.9961$ & $1.5892\times10^{-3}$ & $1.9959$\\\bottomrule
\end{tabular*}
\end{table}

\begin{table}[!htb]
\centering
\caption{Directional derivative errors and convergence rates in $\Omega_{\mathrm{int}}$ for the variable-coefficient problem with $P_2$ elements.}\label{tab:variable-p2}
\small\setlength{\tabcolsep}{4pt}
\begin{tabular*}{\linewidth}{@{\extracolsep{\fill}}r rr rr rr@{}}\toprule
\multicolumn{1}{@{}c}{\multirow{2}{*}[-0.22em]{$N$}} & \multicolumn{2}{c}{$m_1$ ($\sigma_1$)} & \multicolumn{2}{c}{$m_2$ ($\sigma_2$)} & \multicolumn{2}{c}{$m_3$ ($\sigma_2$)}\\
\cmidrule(lr){2-3}\cmidrule(lr){4-5}\cmidrule(lr){6-7}
 & Error & Rate & Error & Rate & Error & Rate\\\midrule
8 & $1.9021\times10^{-2}$ & $*$ & $1.0732\times10^{-2}$ & $*$ & $1.2939\times10^{-2}$ & $*$\\
16 & $2.3921\times10^{-3}$ & $2.9912$ & $1.0224\times10^{-3}$ & $3.3919$ & $1.1848\times10^{-3}$ & $3.4490$\\
32 & $3.0405\times10^{-4}$ & $2.9759$ & $1.2290\times10^{-4}$ & $3.0564$ & $1.3751\times10^{-4}$ & $3.1070$\\
64 & $3.8043\times10^{-5}$ & $2.9986$ & $1.4946\times10^{-5}$ & $3.0396$ & $1.6807\times10^{-5}$ & $3.0323$\\
128 & $4.7540\times10^{-6}$ & $3.0004$ & $1.8429\times10^{-6}$ & $3.0197$ & $2.0767\times10^{-6}$ & $3.0167$\\\bottomrule
\end{tabular*}
\end{table}

\FloatBarrier
\section{Conclusions}
This paper investigates the natural superconvergence of directional derivatives for linear and quadratic SIPG approximations to the Poisson problem on regularly patterned triangular meshes. The superconvergent point--direction pairs are identified through local SIPG correction problems. To rigorously connect these local cancellation conditions to the global numerical solution, we employ Fourier analysis of the global SIPG system to derive uniform elementwise expansions of the gradient error. At the point--direction pairs constructed on the reference cell, the leading terms in the directional derivative error vanish, yielding second-order accuracy for $P_1$ elements and third-order accuracy for $P_2$ elements.
The locations and directions of these point--direction pairs depend on
	the penalty parameter $\sigma$. For $P_1$ elements, we can identify
	three such pairs for any $\sigma>3$. For $P_2$ elements, we identify
	one point--direction pair per triangle at $\sigma_1\approx 7.32029$
	and two at $\sigma_2\approx 10.25224$. All of the directional derivative superconvergence points are valid for general second-order elliptic equations.
Moreover, these directional derivative superconvergence points can potentially be exploited to reconstruct a globally superconvergent gradient through post-processing.

There are still some challenging questions remaining for future research. Our analysis relies on the translation invariance of uniform periodic triangulations. Extending the results to other mesh patterns, nonuniform meshes, and more general boundary conditions will require new analytical techniques. Another important direction is to investigate the natural superconvergence of directional derivatives for higher-order SIPG elements and other DG methods.

\end{document}